\documentclass[11pt]{article}
\usepackage[T1]{fontenc}
\usepackage{lmodern}
\usepackage[a4paper,margin=25mm]{geometry}
\usepackage{amsmath,amssymb,amsthm}
\usepackage{tikz}
\usepackage[bottom]{footmisc}
\usepackage[hidelinks]{hyperref}
\hypersetup{pdftitle={Integer decomposition and prescribed loads in capacitated edge-colourings},
 pdfauthor={Xuanyu Cao, Qiankun Liu and Chunxiang Wang}}
\newtheorem{theorem}{Theorem}
\newtheorem{corollary}{Corollary}[section]
\newtheorem{proposition}[corollary]{Proposition}
\newcounter{mainproof}
\newtheorem{claim}{Claim}[mainproof]
\newenvironment{theoremproof}[1]
  {\stepcounter{mainproof}\begin{proof}[Proof of Theorem~\ref{#1}]}
  {\end{proof}}
\newenvironment{claimproof}
  {%
   \begin{proof}[Proof of the claim]}
  {\end{proof}}

\newcommand{\email}[1]{\mbox{\href{mailto:#1}{\nolinkurl{#1}}}}
\DeclareMathOperator{\conv}{conv}
\title{Integer decomposition and prescribed loads in capacitated edge-colourings}
\author{Xuanyu Cao\thanks{\protect\raggedright School of Mathematics and Statistics,
Central China Normal University, Wuhan, China.
\email{2025112111@mails.ccnu.edu.cn}.}\qquad
Qiankun Liu\thanks{\protect\raggedright Corresponding author. Department of
Mathematics, University of Mississippi, Oxford, MS 38677, USA.
\email{qliu5@go.olemiss.edu}.}\qquad
Chunxiang Wang\thanks{\protect\raggedright School of Mathematics and Statistics,
Hubei Key Laboratory of Mathematical Sciences, Central China Normal
University, Wuhan, China. \email{wcxiang@mail.ccnu.edu.cn}.}}
\date{}
\begin{document}
\begingroup
\makeatletter\let\@fnsymbol\@arabic\makeatother
\maketitle
\endgroup

\begin{abstract}
In Hakimi and Kariv's $f$-edge-colouring, at most $f(v)$ edges of each
colour meet $v$. We study rounding fractional colourings while preserving
prescribed loads, the numbers of edges of each colour on a cut.

For arbitrary nonnegative integer vertex capacities $f$, we prove that
the bounded $f$-matching polytope of every multigraph with outerplanar
simple support has the integer decomposition property. When parallel
edge bundles join the pieces of a graph in a tree, we characterize
which odd-load probabilities can be attained simultaneously with
prescribed edge marginals. Suppose a single fractional $k$-colouring
realizes the prescribed load lists on all bundles and the largest and
smallest loads on each bundle differ by at most two. Then an integral
$k$-colouring realizes the same lists if every piece has outerplanar
support, or if, in each piece, all incident bundles meet at a common
vertex whose deletion leaves the piece bipartite. For a star of pieces
with a bipartite centre and triangular leaves, deciding whether an
integral three-colouring exists is NP-complete even when the fractional
chromatic index is three and the forced load multiset $(0,2,2)$ is
given for every bundle.

Using one auxiliary vertex and parity-preserving exchanges, we prove
that, for each fixed $k$, rounding on planar supports with cofacial
slack is equivalent to Seymour's planar $k$-graph edge-colouring
conjecture. Hence such rounding holds for $1\le k\le8$.

\end{abstract}

\section{Introduction}

Let $G=(V,E)$ be a finite loopless multigraph with individually labelled
edges. For $U\subseteq V$, write $E_G(U)$ for the edges with both ends in
$U$ and $\delta_G(U)$ for those with exactly one end in $U$.
Write $\delta_G(v)=\delta_G(\{v\})$ and $d_G(v)=|\delta_G(v)|$.
For an edge set $M$ put $d_M(v)=|M\cap\delta_G(v)|$, and for a vector
$x\in\mathbb R^E$ put $x(B)=\sum_{a\in B}x_a$ for $B\subseteq E$.
The \emph{simple support} of $G$ is its underlying simple graph, obtained
by replacing each parallel class by one edge. A \emph{ring} is a multigraph whose simple support is a
cycle, and it is \emph{odd} if that cycle has odd length.

Let $f\in\mathbb Z_{\ge0}^{V}$, put $f(U)=\sum_{v\in U}f(v)$, and
denote the incidence vector of $M\subseteq E$ by $\mathbf1_M$.
An \emph{$f$-matching} is a set $M\subseteq E$ such that
$d_M(v)\le f(v)$ at every vertex. Write $\mathcal M_f(G)$ for the
family of these sets. The bounded $f$-matching polytope is
$P_f(G)=\conv\{\mathbf1_M:M\in\mathcal M_f(G)\}$.

For an integral demand $w\in\mathbb Z_{\ge0}^{E}$ and an integer
$k\ge0$, an integral $k$-colouring is a list $M_1,\ldots,M_k\in
\mathcal M_f(G)$ such that $w=\sum_{p=1}^k\mathbf1_{M_p}$, with the
empty sum equal to zero. Empty colour classes are allowed.
For an integer $k\ge1$, a fractional $k$-colouring is a random
$M\in\mathcal M_f(G)$ with $\Pr(a\in M)=w_a/k$ for every $a\in E$,
equivalently $w\in kP_f(G)$. Its distribution is called a \emph{matching law}.
Let $K_f(G,w)$ be the minimum number of colours in an integral colouring
and put $T_f(G,w)=\min\{t\in\mathbb R_{\ge0}:w\in tP_f(G)\}$. In both
definitions an empty minimum is infinite. Both values are zero for $w=0$.
Both are infinite exactly when a positive-demand edge meets a vertex of
capacity zero, since otherwise each unit of demand can receive its own
colour. We call $w$ feasible when $T_f(G,w)<\infty$.
For $w=\mathbf1$ write $\chi'_f(G)=K_f(G,\mathbf1)$ and
$\chi_f^{\prime *}(G)=T_f(G,\mathbf1)$.
For componentwise positive capacities $f\in\mathbb Z_{>0}^{V}$, abbreviated $f>0$, define
\[
 \Delta_f(G)=\max_{v\in V}\left\lceil\frac{d_G(v)}{f(v)}\right\rceil,
 \qquad
 \Gamma_f(G)=\max_{U\subseteq V:\,f(U)\ge2}
       \left\lceil\frac{|E_G(U)|}{\lfloor f(U)/2\rfloor}\right\rceil.
\]
Empty maxima are zero. A subscript $d$ denotes the constant capacity
$f\equiv d$. At threshold $k$, the slack at $v$ is
$s_k(v)=kf(v)-w(\delta_G(v))$. We call the slack \emph{cofacial}
if the simple support admits a plane embedding in which all vertices
with $s_k(v)>0$ lie on the boundary of one face.

Hakimi and Kariv~\cite{HK} introduced edge-colouring with vertex
capacities. Nakano, Nishizeki and Saito~\cite{NNS,NNSfg} studied the
resulting chromatic index and related balancing bounds on parallel
classes. For ordinary edge-colouring, Marcotte~\cite{Marcotte}
studied outerplanar multigraphs, and Seymour~\cite{Seymour} proved
exact rounding on series-parallel multigraphs. For ordinary matching
polytopes, Eisley, Matsushita and Vindas-Mel\'endez~\cite[Section~3.2]{EMV}
observed that integer decomposition can be checked block by block.
For uniform capacity $d$, Aboulker, Aubian and Huang~\cite[Conjecture~23]{AAH}
proposed the bound
$\chi'_d(G)\le\max\{\lceil(\Delta(G)+1)/d\rceil,\Gamma_d(G)\}$.
Chen and Fiujlaali~\cite{CF} obtained a sufficient odd-girth condition.

A planar $k$-graph is a planar $k$-regular loopless multigraph $Q$ with
$|\delta_Q(U)|\ge k$ for every $U$ of odd cardinality. Seymour
conjectured that every planar $k$-graph is $k$-edge-colourable~\cite[p.~34]{SeymourThesis}.
Guenin related this conjecture at each fixed $k$ to packing edge-disjoint
$T$-joins in plane graphs~\cite[Section~2]{Guenin}. The cases $k=4,5$
follow from Guenin's work~\cite[Corollary~1.4]{Guenin}. The cases
$k=6,7,8$ were established in~\cite{DKK}, \cite{CEKS} and \cite{CES},
respectively. Chen and Naserasr~\cite{CN,CNeven} studied regular plane
multigraphs whose duals have treewidth at most three.

We ask for which pairs $(G,f)$ the identity
\[
 kP_f(G)\cap\mathbb Z^E
 =\left\{\sum_{p=1}^k\mathbf1_{M_p}:M_1,\ldots,M_k\in\mathcal M_f(G)\right\}
\]
holds for every integer $k\ge1$. This is the integer decomposition
property of $P_f(G)$. Indeed, the only integer points of $P_f(G)$
are incidence vectors of $f$-matchings, by the coordinate and degree
bounds. Capacities
larger than one allow a single colour to meet several pieces at a
vertex. If pieces are joined by bundles $L_e$ of parallel edges,
we also ask which multisets $\{|M_p\cap L_e|:1\le p\le k\}$, with
multiplicities counted, can be prescribed on all bundles at once.

We first treat a single bundle. Let $G$ consist of disjoint multigraphs
$H_1,H_2$ and a set $L$ of parallel edges joining $r_1\in V(H_1)$
to $r_2\in V(H_2)$. The \emph{load} of an $f$-matching $M$ on this
link is $|M\cap L|$. With $m=w(L)$ and an integer $k\ge2$, define
$t(h)$ for each integer $0\le h\le\min\{k,m\}$ congruent to $m$ modulo two.
To form this multiset of $k$ loads, start with $h$ ones and $k-h$
zeros and add two to a smallest entry at each step until their sum
is $m$. Each step determines the next multiset uniquely, and the largest
and smallest entries of the resulting list differ by at most two.
A fractional colouring \emph{realizes} a list if the
probability of each load is its multiplicity in the list divided by $k$.

To determine whether a fractional colouring with edge marginals $w/k$
can realize the load list $t(h)$ on $L$, we use inequalities for each
piece $H_i$ and for each subset of $L$. For $i\in\{1,2\}$, take
$W\subseteq V(H_i)$ containing $r_i$ and $F\subseteq\delta_{H_i}(W)$.
Put
\(
 s_i(W,F)=k(f(W)+|F|)-2w(E_{H_i}(W))-2w(F)-m.
\)
For $I\subseteq L$, put $d(I)=m+k|I|-2w(I)$.
To express the parity conditions, for real $h\in[0,k]$ and integer $a$,
set $\eta_h(a)=h$ if $a$ is even and $\eta_h(a)=k-h$ if $a$ is odd.

\begin{theorem}\label{thm:one}
Let $k\ge2$ be an integer, let $w\in kP_f(G)$ be integral, and put
$m=w(L)$. Fix an integer $h$ such that $0\le h\le\min\{k,m\}$ and
$h\equiv m\pmod{2}$. There exists a fractional $k$-colouring with edge
marginals $w/k$ realizing $t(h)$ on $L$ if and only if the
\hypertarget{test-single}{\emph{single-link inequalities}}
\[
  s_i(W,F)\ge \eta_h\bigl(f(W)+|F|\bigr)
  \qquad\text{and}\qquad
  d(I)\ge \eta_h(|I|)
\]
hold for each $i\in\{1,2\}$, every $W\subseteq V(H_i)$ containing
$r_i$, every $F\subseteq\delta_{H_i}(W)$, and every $I\subseteq L$.

Call an integer $h$ satisfying the stated range and parity conditions
\emph{admissible} if it satisfies both families of inequalities. The admissible values
form a nonempty interval in $m+2\mathbb Z$. In every integral
$k$-colouring of $(G,f,w)$, the number of colours with odd load on $L$
is admissible.

The bound of two on the difference between the largest and smallest
loads on $L$ is sharp even when the simple support of each of $H_1$
and $H_2$ is a triangle and every edge has demand one.
\end{theorem}

Let $\mathcal T$ be a tree, and let $H_z$, $z\in V(\mathcal T)$, be
pairwise vertex-disjoint graphs, called pieces. Form $G$ from their
disjoint union as follows. For each edge $e=zz'$ of $\mathcal T$,
choose one vertex in $H_z$ and one in $H_{z'}$, and join them by a
bundle $L_e$ of parallel edges. We call $L_e$ a \emph{link} and its
two endpoints the \emph{ports} of that link in their respective pieces.
Several links incident with the same piece may use the same port.
The links are the only edges between distinct pieces.

For each link $L_e$, put $m_e=w(L_e)$ and prescribe $k$ nonnegative
integer loads $t_{e,1},\ldots,t_{e,k}$ whose sum is $m_e$. On each
link, the largest and smallest prescribed loads differ by at most two.
Only the multiset of loads is prescribed, so the entries may be
permuted independently on different links. Let $j_e$ be the smallest
prescribed load on $L_e$. Let $c_e$ count the entries equal to $j_e+1$
and $b_e$ those equal to $j_e+2$. The remaining $k-c_e-b_e$ entries
are equal to $j_e$.

The prescribed lists are \emph{simultaneously fractionally realizable}
if there is a single random $f$-matching $M$ of $G$ with edge
marginals $w/k$ such that, for every link $L_e$ and every nonnegative
integer $t$,
\[
  \Pr\bigl(|M\cap L_e|=t\bigr)
  = \frac{|\{p\in\{1,\ldots,k\}:t_{e,p}=t\}|}{k}.
\]

Every colour uses at least $j_e$ units of capacity at the port $v$ of
link $e$. To record the remaining zero, one or two units, use two private
vertices $A,B$ of capacity one at $v$. The residual loads $0,1,2$
are encoded by selecting $\{AB\}$, $\{vA\}$ and $\{vA,Bv\}$,
respectively (Figure~\ref{fig:triangle}). Counting their uses over the
$k$ entries gives the following multiplicities of unit-demand edges in
the \emph{augmented piece} $\widehat H_z$.
\[
 \begin{array}{c|ccc}
  \text{pair}&vA&AB&Bv\\ \hline
  \text{multiplicity}&b_e+c_e&k-b_e-c_e&b_e
 \end{array}
\]
The demands on the original piece edges are retained. At each port $v$
subtract $j_e$ from $f(v)$ for every incident link $e$. A negative
residual capacity makes the augmented piece infeasible.
The \hypertarget{test-margin}{\emph{margin condition}} on link $e$ requires
$w(I)\le\sum_{p=1}^k\min\{|I|,t_{e,p}\}$ for every $I\subseteq L_e$.
To express feasibility in the original graph, fix a piece $H$,
$W\subseteq V(H)$ and $F\subseteq\delta_H(W)$. Let $A(W)$ consist
of the links whose port in $H$ belongs to $W$. Put
\[
 s_H(W,F)=k(f(W)+|F|)-2w(E_H(W))-2w(F)-\sum_{e\in A(W)}m_e.
\]
The \hypertarget{test-piece}{\emph{piece inequalities}} require
\(
 s_H(W,F)+\sum_{e\in A(W)\setminus D}h_e+
             \sum_{e\in D}(k-h_e)\ge k
\)
for every such $H,W,F$ and every $D\subseteq A(W)$ with $f(W)+|F|+|D|$ odd.
The \hypertarget{test-label}{\emph{label inequalities}} on $L_e$ require
$m_e+k|I|-2w(I)\ge\eta_{h_e}(|I|)$ for every $I\subseteq L_e$.
After division by $k$ these are the forbidden-set inequalities for
even parity on the edge indicators and the additional bit recording
odd load~\cite{Jeroslow}. Indeed, the number of selected link labels
and its odd-load bit have even sum. Write $t(h_e)$ for the canonical list
constructed with total demand $m_e$ and $k$ positions.

\begin{theorem}\label{thm:tree}
Let $k\ge2$ be an integer, and let $w$ be an integral demand vector
satisfying $0\le w_a\le k$ for every $a\in E(G)$ and
$w(\delta_G(v))\le kf(v)$ for every $v\in V(G)$.

A vector $h\in\mathbb R^{E(\mathcal T)}$ satisfies
\(
  h_e=k\Pr\bigl(|M\cap L_e|\text{ is odd}\bigr)
  \;\text{for every }e\in E(\mathcal T)
\)
for some fractional $k$-colouring $M$ with edge marginals $w/k$ if and
only if $0\le h_e\le\min\{k,m_e\}$ for every $e$ and $h$ satisfies
the \hyperlink{test-piece}{piece inequalities} and the
\hyperlink{test-label}{label inequalities}. The region defined by
these inequalities is nonempty if and only if $w\in kP_f(G)$. If $h$
is an integral point of this region and $h_e\equiv m_e\pmod{2}$ for
every $e$, then a single fractional $k$-colouring with edge marginals
$w/k$ realizes the canonical list $t(h_e)$ on every link $L_e$.

Now prescribe on each link $L_e$ a list of $k$ nonnegative integer
loads with sum $m_e$, and suppose that the largest and smallest entries
of each list differ by at most two. These lists are simultaneously
realizable by a fractional $k$-colouring if and only if every augmented
piece admits a fractional $k$-colouring of its prescribed demands and
the \hyperlink{test-margin}{margin condition} holds on every link. The same equivalence holds for
integral $k$-colourings, with an integral $k$-colouring required on
each augmented piece. Whenever $w\in kP_f(G)$, at least one such family
of lists is simultaneously realizable by a fractional $k$-colouring.
\end{theorem}

Theorem~\ref{thm:tree} characterizes the load lists that can be realized
simultaneously by a fractional colouring. We now give conditions under
which an integral colouring realizes the same lists.

\begin{theorem}\label{thm:idp}
\textup{(i)} If $G$ has outerplanar simple support, then $P_f(G)$ has
the integer decomposition property for every
$f\in\mathbb Z_{\ge0}^{V(G)}$.

\textup{(ii)} Suppose that $G$ is a tree of pieces, each with outerplanar
simple support. The links may use arbitrary ports in each piece.
Fix an integer $k\ge2$, and prescribe a list of $k$ loads on each link
such that the largest and smallest entries of each list differ by at
most two. If a single fractional $k$-colouring realizes all the lists,
then a single integral $k$-colouring realizes them all.

\textup{(iii)} Suppose that $G$ is a tree of pieces and that each piece
$H_z$ has a vertex $r_z$ at which all its incident links meet. If
$H_z-r_z$ is bipartite for every $z$, then $P_f(G)$ has the integer
decomposition property for every $f\in\mathbb Z_{\ge0}^{V(G)}$.
Moreover, for every integer $k\ge2$, the simultaneous realization
statement in \textup{(ii)} holds for this class of graphs. In particular,
if $h$ is an integral point of the region in Theorem~\ref{thm:tree}
and $h_e\equiv m_e\pmod{2}$ for every $e$, then one integral
$k$-colouring realizes the canonical list $t(h_e)$ on every link $L_e$.

\textup{(iv)} Fix an integer $k\ge1$. The assertion that every planar
$k$-graph admits a proper $k$-edge-colouring is equivalent to the
following rounding property. For every multigraph $G$ with planar
simple support and every $f\in\mathbb Z_{\ge0}^{V(G)}$, each integral
demand vector $w\in kP_f(G)$ with cofacial slack can be written as
$w=\sum_{p=1}^k\mathbf1_{M_p}$ for some
$M_1,\ldots,M_k\in\mathcal M_f(G)$.
\end{theorem}

Prescribing the load multiset on each link still leaves the choice of
which colours carry those loads. Even when the central piece is
bipartite, the choices on different links must be compatible. To prove
NP-hardness, we reduce from the problem of deciding whether a cubic
graph admits a proper three-edge-colouring~\cite{Holyer}.

\begin{theorem}\label{thm:hard}
Deciding whether $\chi'_f(G)\le3$ is NP-complete even under the
following restrictions. The pieces form a star with a connected
bipartite centre, and the simple support of each leaf is a triangle.
Each link consists of four parallel edges, and distinct links use
distinct ports at the centre. Every edge has demand one,
$f(v)\in\{1,2\}$ for every vertex $v$, and $\chi_f^{\prime *}(G)=3$.

The problem remains NP-complete when the links are given as part of
the input and the load multiset $(0,2,2)$ is prescribed on each link.
In fact, in every instance produced by the reduction, every fractional
three-colouring gives each link load zero with probability $1/3$ and
load two with probability $2/3$.

More generally, fix an integer $k\ge2$. Every loopless multigraph $Q$
with at least one edge admits a representation by a star of pieces
with a bipartite centre. The resulting instance admits an integral
$k$-colouring if and only if $Q$ admits a proper $k$-edge-colouring.
The corresponding equivalence holds for fractional $k$-colourings.
If $Q$ is connected, the centre of the star is connected.
\end{theorem}

Section~\ref{sec:loads} proves Theorems~\ref{thm:one}
and~\ref{thm:tree}, first for a single link and then for simultaneous
loads on a tree of pieces. Section~\ref{sec:decomposition} proves
Theorem~\ref{thm:idp} and derives its rounding consequences.
For positive capacities, Corollary~\ref{cor:rounding} gives
$\chi'_f(G)=\max\{\Delta_f(G),\Gamma_f(G)\}$ on outerplanar supports
and on the rooted trees of pieces in Theorem~\ref{thm:idp}\textup{(iii)}.
For $f\equiv d$, this verifies Conjecture~23 of Aboulker, Aubian and
Huang~\cite{AAH} on these classes with degree term
$\lceil\Delta(G)/d\rceil$ in place of $\lceil(\Delta(G)+1)/d\rceil$.
Corollary~\ref{cor:cofacial} treats cofacial slack for $1\le k\le8$,
and Proposition~\ref{prop:factor} gives a factor criterion for arbitrary
prescribed loads on two odd rings. Section~\ref{sec:hard} proves
Theorem~\ref{thm:hard} and constructs an instance with fractional
optimum three and integral optimum four.

\section{Proofs of Theorems 1 and 2}\label{sec:loads}

\begin{theoremproof}{thm:one}

Let $M$ be a random $f$-matching with marginals $w_a/k$. Write
$S=M\cap L$, $T=|S|$, $m=w(L)$ and $h^*=k\Pr(T\text{ odd})$.
Fix $r_i\in W\subseteq V(H_i)$ and $F\subseteq\delta_{H_i}(W)$.
Counting the ends of $M$ at vertices of $W$ gives the identity
\[
 \begin{aligned}
 &f(W)+|F|-2|M\cap(E_{H_i}(W)\cup F)|-T\\
 &\qquad=\sum_{v\in W}\bigl(f(v)-d_M(v)\bigr)
       +|M\cap(\delta_{H_i}(W)\setminus F)|+|F\setminus M|.
 \end{aligned}
\]
Each summand is nonnegative, and the expression on the left has
parity $f(W)+|F|-T$ and expectation $s_i(W,F)/k$. Similarly,
$|I\mathbin{\triangle}S|$ has parity $|I|+T$ and expectation
$d(I)/k$ for $I\subseteq L$. A nonnegative integer is at least one
whenever it is odd, so taking expectations gives
$s_i(W,F)\ge\eta_{h^*}(f(W)+|F|)$ and $d(I)\ge\eta_{h^*}(|I|)$.
A law realizing $t(h)$ has $h^*=h$. Sampling a uniform row of an
integral colouring makes $h^*$ the number of odd rows, whatever the
row loads. Their total load is $m$, so the number of odd rows
is also congruent to $m$ modulo two. This proves both necessity assertions.
Since $\mathbf1_{\{T\text{ odd}\}}\le T$, we have
$h^*\le k\mathbb{E}[T]=m$. Together with $0\le h^*\le k$, this shows that the interval
cut out by the \hyperlink{test-single}{single-link inequalities} and $0\le h\le\min\{k,m\}$ contains $h^*$.
To see that the interval contains an integer of the prescribed parity,
note that $s_i(W,F)\equiv k(f(W)+|F|)-m\pmod2$ and
$d(I)\equiv k|I|+m\pmod2$. In each even case the upper bound on $h$
is therefore congruent to $m$ modulo two. In each odd case subtracting
the corresponding quantity from $k$ gives a lower bound with the
same parity. The additional upper bound $m$ also has this parity.
Thus the upper endpoint is integral and has the required parity
unless it equals $k$ and $k\not\equiv m\pmod2$. In that case every
positive lower bound is at most $k-1$ by parity, so $k-1$ lies in
the interval. Either way there is an admissible $h$.

To prove sufficiency we establish four claims about the bounded matching
polytope and the auxiliary pieces. We give the gluing and parity
arguments for a tree of pieces so that they also apply to
Theorem~\ref{thm:tree}.

We use Edmonds's description of the bounded $f$-matching polytope in
the form given by Glock~\cite[Theorem~2]{Glock}. A vector
$x\in\mathbb R^{E(G)}$ belongs to $P_f(G)$ if and only if it satisfies
the edge bounds $0\le x_a\le1$ for every $a\in E(G)$, the degree bounds
$x(\delta_G(v))\le f(v)$ for every $v\in V(G)$, and the
\hypertarget{test-blossom}{\emph{blossom inequalities}}
\(
  2x(E_G(U))+2x(F)\le f(U)+|F|-1
\)
for all $U\subseteq V(G)$ and $F\subseteq\delta_G(U)$ such that
$f(U)+|F|$ is odd.

When $f(U)+|F|$ is even, the corresponding upper bound is
$f(U)+|F|$. It follows directly from the edge and degree bounds, since
\[
  2x(E_G(U))+2x(F)
  = \sum_{v\in U}x(\delta_G(v))
    +x(F)-x(\delta_G(U)\setminus F)
  \le f(U)+|F|.
\]
If $f(v)=0$, nonnegativity and the degree bound at $v$ force
$x_a=0$ for every edge $a$ incident with $v$. We may therefore delete
these edges and restore their zero coordinates afterwards. If no edges
remain, the polytope consists only of the zero vector.

The auxiliary edges in the construction below all have demand one.
The first claim reduces the blossom tests involving these edges.

\begin{claim}\label{cl:unitboundary}
Let $g$ be a nonnegative integral vertex capacity, $k\ge2$ an integer,
and $w$ integral with $0\le w_a\le k$ and $w(\delta(v))\le kg(v)$.
Fix a set of edges of demand one. To test $w/k$ against
the \hyperlink{test-blossom}{blossom inequalities} with capacity $g$, it suffices to use cut
selections disjoint from this set.
\end{claim}
\begin{claimproof}
Assume that all the indicated reduced tests hold. Fix $U$ and
$F'\subseteq\delta(U)$ with $g(U)+|F'|$ odd. Remove the designated
edges from $F'$ to obtain $F_0$, and put $t=|F'\setminus F_0|$.
Write $B(F)=k(g(U)+|F|)-2w(E(U))-2w(F)$. We must show $B(F')\ge k$.
Summing the weighted degrees over $U$ counts internal edges twice and
boundary edges once. Consequently
\[
 B(F_0)=\sum_{v\in U}\bigl(kg(v)-w(\delta(v))\bigr)
       +w(\delta(U)\setminus F_0)+\sum_{a\in F_0}(k-w_a).
\]
All terms on the right are nonnegative by the degree and box
bounds, and the $t$ removed edges each contribute one to
$w(\delta(U)\setminus F_0)$. Thus $B(F_0)\ge t$. Each restored edge
adds $k-2$ to $B$, so $B(F')=B(F_0)+t(k-2)$. If $t$ is even, then
$g(U)+|F_0|$ is odd and the reduced test yields $B(F_0)\ge k$.
Since $k\ge2$, also $B(F')\ge k$. If $t$ is odd, then $g(U)+|F_0|$
is even, so $B(F_0)$ is an even integer at least $t\ge1$.
It follows that $B(F')\ge2+t(k-2)\ge k$. This includes $k=2$.
\end{claimproof}

For the next three claims, let $G$ be a tree of pieces with
$0\le w_a\le k$ on each edge and $w(\delta_G(v))\le kf(v)$ at each
vertex. These bounds hold for the two-piece graph of the theorem
because $w\in kP_f(G)$.

For a list on link $e$ write $j_e$ for its minimum and $c_e,b_e$ for
the multiplicities of $j_e+1,j_e+2$. A row--label matrix for $e$ is
a zero-one matrix with row sums $t_{e,1},\ldots,t_{e,k}$ and column
sums $w_a$ for $a\in L_e$. Each link list can be ordered independently.
In the augmented pieces the minima are subtracted cumulatively at a
shared port. A link of total demand zero has the all-zero list, and
each of its two auxiliary triangles reduces to a disjoint bundle of $k$ edges $AB$.

\begin{claim}\label{cl:linkmatrix}
For a link $L$ with integral demands $0\le w_a\le k$ and nonnegative
integer row sums $t_1,\ldots,t_k$ of total $m=w(L)$, a row--label
matrix exists exactly when the \hyperlink{test-margin}{margin condition} holds. For a canonical
list $t(h)$ this is equivalent to the \hyperlink{test-label}{label inequalities} on $L$.
\end{claim}
\begin{claimproof}
Give the arcs from the source to labels $a$, from every label to every
row $p$, and from rows to the sink capacities $w_a,1,t_p$, respectively.
The total capacities out of the source and into the sink both equal $m$.
An integral flow of value $m$ therefore saturates both sets of arcs.
Its label-to-row flows are the entries of a zero-one matrix with the
required sums. Conversely, any such matrix gives a flow of value $m$.
Fix the set $I$ of labels on the source side of a cut. Labels outside
$I$ contribute $m-w(I)$. Putting row $p$ on the source side costs
$t_p$, and putting it on the sink side costs $|I|$. These choices are
independent for different rows. The minimum cut capacity for this $I$
is therefore $m-w(I)+\sum_p\min\{|I|,t_p\}$. The max-flow min-cut
theorem and integrality of flows give the \hyperlink{test-margin}{margin condition}.

For $t(h)$, adding two to a smallest entry preserves every row parity.
If the old minimum is $u$ and the old maximum is at most $u+2$, every
entry after the addition still lies between $u$ and $u+2$. The initial
entries differ by at most one, so induction gives a difference of at
most two between the largest and smallest final entries. Exactly
$h$ entries are odd. If the minimum is $j$ and the
frequencies at $j+1,j+2$ are $c,b$, then $m=kj+c+2b$ and
$c=h$ for even $j$, $c=k-h$ for odd $j$. The margins for $|I|\le j$
follow from $w_a\le k$, and those for $|I|\ge j+2$ from $w(I)\le m$.
For $|I|=j+1$ precisely the $b$ rows of size $j+2$ lose one unit
when truncated at $|I|$. The margin is therefore $w(I)\le m-b$,
precisely the label inequality since $\eta_h(j+1)=k-c$ and
$d(I)-(k-c)=2(m-b-w(I))$, where $d(I)=m+k|I|-2w(I)$.
Conversely, if the matrix exists, let $S_p$ be its set of labels in
row $p$. The column sums give $\sum_p|I\cap S_p|=w(I)$ and the row
sums give $\sum_p|S_p|=m$. Thus $d(I)=\sum_p|I\mathbin{\triangle}S_p|$.
Each row with $|S_p|\not\equiv |I|\pmod2$ contributes at least one.
There are $h$ such rows for $|I|$ even and $k-h$ for $|I|$ odd,
which gives all the label inequalities.
\end{claimproof}

\begin{figure}[htbp]
\centering
\begin{tikzpicture}[font=\small, line cap=round, chosen/.style={line width=1.25pt}]
  \foreach \offset/\loadtext/\caseid in {0/{j}/0,3.4/{j+1}/1,6.8/{j+2}/2}{
    \begin{scope}[xshift=\offset cm]
      \coordinate (r) at (0,0);
      \coordinate (A) at (.85,1.15);
      \coordinate (B) at (1.7,0);
      \draw[dashed,gray] (r)--(A)--(B)--cycle;
      \ifnum\caseid=0 \draw[chosen] (A)--(B); \fi
      \ifnum\caseid>0 \draw[chosen] (r)--(A); \fi
      \ifnum\caseid=2 \draw[chosen] (r)--(B); \fi
      \fill (r) circle (1.8pt) node[left] {$v$};
      \fill (A) circle (1.8pt) node[above] {$A$};
      \fill (B) circle (1.8pt) node[right] {$B$};
      \node at (.85,-.40) {load $\loadtext$};
    \end{scope}
  }
\end{tikzpicture}
\caption{The auxiliary triangle at one end of a link. Each solid segment
represents one selected edge. After $j$ units have been reserved at
$v$, the three loads have frequencies $k-b-c$, $c$ and $b$ in the list.}
\label{fig:triangle}
\end{figure}
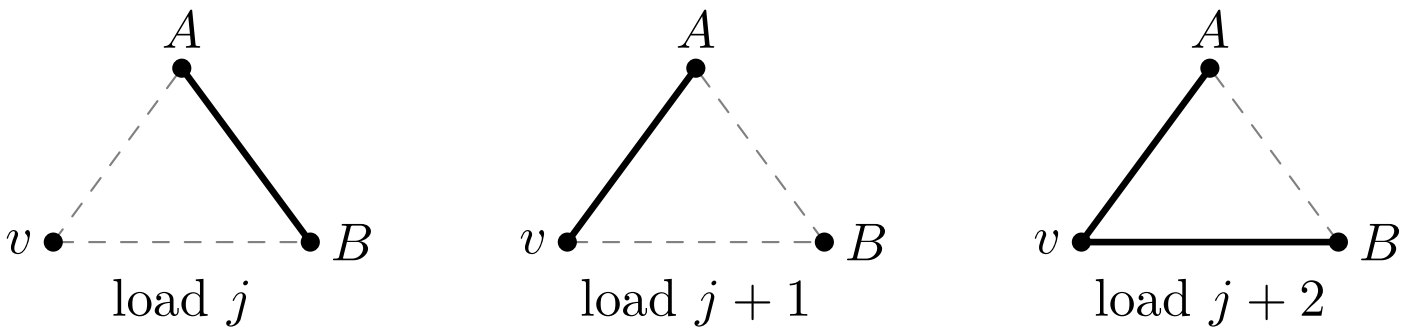

\begin{claim}\label{cl:treeglue}
For fixed lists whose entries on each link differ by at most two, a list-respecting global
fractional colouring exists exactly when every augmented piece is
fractionally feasible at $k$ and each link admits its row--label
matrix. The same equivalence holds with integral colourings throughout.
\end{claim}
\begin{claimproof}
Start with an integral or fractional colouring realizing the lists.
In the integral case take each colour in turn, and in the fractional
case sample a matching from the given law. Restrict the matching to
the original edges of each piece. At a link end of load
$j_e+s$, insert $AB$ for $s=0$, $vA$ for $s=1$, and $vA,Bv$ for $s=2$.
The degree at the port decreases by exactly $j_e$ for each incident link.
Thus the reduced capacity holds even when several links share a
port. The three edge types $vA,AB,Bv$ are used, respectively, in
$b_e+c_e,k-b_e-c_e,b_e$ positions. In an integral colouring assign
their parallel copies bijectively to these positions. In a fractional
colouring a type of multiplicity $n>0$ is required with probability
$n/k$. Choosing a copy uniformly then gives each copy marginal
$(n/k)(1/n)=1/k$. A type of multiplicity zero is never required.
The old edge marginals are preserved and both private capacities hold.

An integral colouring gives the link matrix directly. For a fractional
colouring, let $T=|M\cap L_e|$ and put $x_{pa}=\Pr(a\in M\mid T=t_{e,p})$.
A load occurring $n_t>0$ times has probability $n_t/k>0$, so the
conditioning is well defined. The row sum is the conditional expectation
of the load, namely $t_{e,p}$. Grouping equal loads in a fixed column gives
\[
 \sum_{p=1}^k x_{pa}
  =\sum_{t:\,n_t>0} n_t\Pr(a\in M\mid T=t)
  =k\Pr(a\in M)=w_a.
\]
Since $0\le x_{pa}\le1$, this is a feasible flow of full
value in Claim~\ref{cl:linkmatrix}, hence an integral matrix exists.

Conversely, in every augmented piece the demands at $A$ sum to $k$,
so its unit capacity is attained in every colour or almost surely.
If a $Bv$ edge is present, capacity one at $B$ excludes $AB$,
so $A$ must use $vA$. Thus residual load zero is exactly the event that $AB$
is used, and residual load two is the event that $Bv$ is used. Each type
contributes at most one copy. Its total demand determines its frequency,
so the frequencies of residual loads $0,1,2$ in Figure~\ref{fig:triangle} are
$k-b_e-c_e,c_e,b_e$, respectively, divided by $k$ for a matching law.

Root the tree. For integral colourings, permute the entire palette of
each child to align its loads with those already fixed on the parent
link. Assign the matrix rows bijectively within each group of equal
load. A child has only one parent link, so this permutation preserves
every ordering fixed earlier. It merely fixes the ordering that will
be used on the child's own links when its children are visited.

For fractional colourings, sample the root from its prescribed law.
When visiting a child $z$, let $t$ be the parent's auxiliary load on
their link $e$ plus $j_e$. Sample the \emph{entire} child matching from
$\nu_z(\,\cdot\mid T_e=t)$, where $\nu_z$ is its prescribed law and
$T_e$ is its auxiliary load plus $j_e$. If $t$ occurs $n_t$ times in
the list, it has probability $n_t/k$ at either end. Averaging these
conditional laws therefore recovers $\nu_z$, preserving in particular
the dependence among all loads at $z$. In fact, for any event $B$ in
the child's matching space, its unconditional probability after this
step is $\sum_{t:n_t>0}(n_t/k)\nu_z(B\mid T_e=t)=\nu_z(B)$.
Induction gives every piece
its prescribed law. On each link choose a row uniformly among the
$n_t$ rows of its sampled load. Each row has unconditional probability
$(n_t/k)/n_t=1/k$, giving label $a$ marginal $w_a/k$.

In either construction let $I_v$ index the links at port $v$ and
let $d_0(v)$ count the retained old edges there. Before lifting,
the auxiliary triangles use $\sum_{e\in I_v}(T_e-j_e)$ units at $v$,
whose reduced capacity is $f(v)-\sum_{e\in I_v}j_e$. Adding back the
reserved units shows that the new degree
$d_0(v)+\sum_{e\in I_v}T_e$ is at most $f(v)$. On each link we insert
the chosen row of original labels only once. Both ports therefore
see the same edges, with the required multiplicities or marginals.
\end{claimproof}

The local blossom inequalities give a description of the same
feasibility test in the original piece, without its private vertices.

\begin{claim}\label{cl:jointcuts}
On each link let $0\le h_e\le\min\{k,m_e\}$ be an integer with
$h_e\equiv m_e\pmod2$, and use its canonical list. The augmented
piece at $H$ is fractionally feasible if and only if
the \hyperlink{test-piece}{piece inequalities} hold for every admissible $W,F,D$ at $H$.
\end{claim}
\begin{claimproof}
Let $j_e$ be the minimum load on link $e$ and let $b_e,c_e$ count the entries
$j_e+2,j_e+1$. At an old vertex $v$, the difference between $k$ times
the reduced capacity and the augmented weighted degree equals
$kf(v)-w(\delta_G(v))$, since the triangle replaces $m_e$ by
$2b_e+c_e=m_e-kj_e$ at each link end. Thus the residual capacity is
nonnegative, the degree bound holds even for zero capacity, and all
demands incident with a zero-capacity vertex vanish. The two new
vertices of each triangle have weighted degrees $k$ and $k-c_e$.
Original edges retain their box bounds, and every new edge has demand
one. Moreover,
\[
 s_H(W,F)=\sum_{v\in W}\bigl(kf(v)-w(\delta_G(v))\bigr)
 +w(\delta_H(W)\setminus F)+\sum_{a\in F}(k-w_a)\ge0.
\]

By Claim~\ref{cl:unitboundary} it suffices to test vertex sets
$U\subseteq V(\widehat H)$ with boundary selection consisting only
of old edges. Put $W=U\cap V(H)$. An old edge crosses $U$ precisely
when it crosses $W$ in $H$, so the possible boundary selections are
exactly the subsets $F$ of $\delta_H(W)$. Relative to $s_H(W,F)$,
the contribution of the private vertices at a port $v$ is as follows.
\[
 \begin{array}{c|cccc}
 U\cap\{A,B\} & \varnothing & \{A\} & \{B\} & \{A,B\}\\ \hline
 v\in W      & 2b_e+c_e & k-c_e & k+c_e & c_e\\
 v\notin W   & 0        & k     & k     & 2(b_e+c_e)
 \end{array}
\]
To verify the table, let $x,y$ indicate whether $A,B$ belong to $U$.
When $v\in W$, restoring the term $m_e$ from $s_H(W,F)$ and reducing
the capacity at $v$ by $j_e$ adds $m_e-kj_e=2b_e+c_e$.
The selected private vertices add $k(x+y)$. The internal edges to be
counted twice have total demand $(b_e+c_e)x+b_e y+(k-b_e-c_e)xy$.
When $v\notin W$, only the term $k(x+y)$ and the internal $AB$ term
$-2(k-b_e-c_e)xy$ remain. Contributions add even at coincident ports, as
the auxiliary vertices and edges of different triangles are disjoint.
An odd choice at an outside port contributes $k$ by itself. Since
$s_H(W,F)$ and all other increments are nonnegative, the odd blossom
test then holds. The minimum even contribution outside is zero. At an
inside port write $y_e$ for the parity of the number of new vertices chosen.
The attainable minimum for $y_e=0,1$ is $c_e,k-c_e$, respectively.
Set $D=\{e\in A(W):y_e+j_e\text{ is odd}\}$. As $c_e=h_e$ for
even $j_e$ and $c_e=k-h_e$ for odd $j_e$, these minima are $h_e$
off $D$ and $k-h_e$ on $D$. The parity of the augmented capacity
sum plus $|F|$ is $f(W)+|F|+|D|$ modulo two when all outside
choices have even size. Indeed, the old capacities have lost
$\sum_{e\in A(W)}j_e$, while the selected private vertices contribute
$\sum_{e\in A(W)}y_e$ modulo two. For each $D$ take the empty
choice at every outside port and a minimizing choice of the specified
parity at each inside port. Their union is a single vertex set
because different links use disjoint private vertices. Thus the
left side of the corresponding \hyperlink{test-piece}{piece inequality} is the attained minimum over this
class of selections. The odd blossom tests require each such minimum
to be at least $k$. When $A(W)=\varnothing$, the only possible $D$
is empty. If $f(W)+|F|$ is odd, the test is then $s_H(W,F)\ge k$.
If it is even, an odd test must use an odd number of private vertices
at some outside port and has already been verified.
\end{claimproof}

We return to the single link. Fix an admissible $h$ and view the two shores as a two-piece tree.
For $r_i\in W$, the choice of $D$ for which $f(W)+|F|+|D|$ is odd in the \hyperlink{test-piece}{piece inequality}
is empty if $f(W)+|F|$ is odd and consists of the link if it is even.
For either choice, the resulting inequality is
$s_i(W,F)\ge\eta_h(f(W)+|F|)$.
For $r_i\notin W$, $A(W)$ is empty and the required odd blossom
inequality follows by restricting the given law with marginals $w/k$
to $H_i$. Claim~\ref{cl:jointcuts} now gives feasible augmented shores,
Claim~\ref{cl:linkmatrix} gives the matrix from the label inequalities,
and Claim~\ref{cl:treeglue} realizes $t(h)$. Each single-link inequality bounds $h$ from one side. Intersecting these bounds
with $[0,\min\{k,m\}]$ and then with $m+2\mathbb Z$ gives precisely
the asserted interval in steps of two.

To see that the bound of two on the load difference is sharp, take two triangles on respective
copies of $r,a,b$, double $ra$ and $rb$ in each, and join the two
roots $r$ by two edges. Give each root capacity two, all other
vertices capacity one, and every edge demand one. At $k=3$ every
vertex is saturated almost surely because its degree is three times
its capacity. In either triangle, $ab$ is present with probability
$1/3$. When it is present the root must use both connectors, whereas
when it is absent both $a$ and $b$ must use edges to the root,
leaving no room for a connector. Thus even a fractional colouring
must realize $(0,0,2)$. An integral realization uses both copies of
$ab$ (one from each triangle) and both connectors in one colour,
and one edge of each doubled pair in each of the other two colours.
\end{theoremproof}

Even if splitting the connectors into pendant edges gives a
three-colouring on each shore, their load constraints can conflict.

\begin{corollary}\label{cor:fourvertices}
Let $G$ have vertices $u,a,b,x$, two copies of each of $ua,ub,ux$,
and one copy of $ab$. With unit demands and capacities
$f(u)=2$, $f(a)=f(b)=f(x)=1$, one has
$\chi_f^{\prime *}(G)=7/2$ and $\chi'_f(G)=4$.
\end{corollary}
\begin{proof}
Split each edge $ux$ into a pendant edge at $u$ and a pendant edge at
$x$, giving each of the four new leaves capacity one. On the triangle
shore, one colour uses $ab$ and both pendants, and each of the other
two colours uses one copy of $ua$ and one of $ub$. Three colours are
necessary there because $a$ has degree three and capacity one. The
two pendants at $x$ require exactly two colours. If the intact graph
had a fractional three-colouring, Theorem~\ref{thm:one} would give
an admissible $h$. With $F=\varnothing$ and $m=2$, on $W=\{u,a,b\}$
one has $f(W)=4$ and $s_1=3\cdot4-2\cdot5-2=0$, so the test at this shore
forces $h=0$. On $W=\{x\}$ one has $f(W)=1$ and $s_2=3-2=1$, so the
same test requires $3-h\le1$. These requirements are incompatible.
For the exact value, $f(V)=5$ allows at most two edges per matching.
If the seven unit demands have fractional weight $t$, the expected
size of a matching with marginals $1/t$ is $7/t\le2$. Thus $t\ge7/2$.
Label the copies of $ua,ub,ux$ by $A_i,B_i,X_i$ for $i=1,2$.
Consider the cyclic order $ab,X_1,A_1,B_1,A_2,B_2,X_2$.
The two neighbours of $ab$ are disjoint from it. Every other
consecutive pair consists of edges meeting at $u$ with distinct
opposite ends, so it respects $f(u)=2$ and the other unit capacities.
Choosing one of the seven consecutive pairs uniformly gives each
edge marginal $2/7$, attaining the fractional lower bound. An integral
colouring needs at least $\lceil7/2\rceil=4$ colours. The four classes
$\{ab,X_1\}$, $\{A_1,B_1\}$, $\{A_2,B_2\}$ and $\{X_2\}$ attain it.
\end{proof}

We now consider all links of the tree at once. The local claims used
in the proof of Theorem~\ref{thm:one} apply to the full tree.

\begin{theoremproof}{thm:tree}

For fixed lists, Claim~\ref{cl:treeglue} reduces both fractional and
integral realizability to feasibility of the augmented pieces and
existence of a matrix on each link. By Claim~\ref{cl:linkmatrix},
these matrices exist exactly when every link satisfies the
\hyperlink{test-margin}{margin condition}. We next show that at least
one suitable family of lists exists whenever $w\in kP_f(G)$.

\begin{claim}\label{cl:simultaneous}
If $w\in kP_f(G)$, one can choose integral load lists on all links
so that every augmented piece is fractionally feasible at $k$ and
every link has a row--label matrix. On each link the largest and
smallest entries of the chosen list differ by at most two.
\end{claim}
\begin{claimproof}
We induct on the number of links. For a single piece there is no
list to choose, and feasibility is the hypothesis $w\in kP_f(G)$.
Otherwise, regard one leaf as the first piece and the whole remainder,
including its internal links, as the second. Theorem~\ref{thm:one}
applied to this two-piece tree gives a fractional colouring realizing
a canonical list on their common link. The forward implication of
Claim~\ref{cl:treeglue} gives a feasible augmented leaf, a feasible
augmented remainder and a row--label matrix. Record the leaf's list
and matrix. In the remainder retain the triangle at the parent port
and its capacity reduction.

The remainder now has one fewer link. Applying the induction
hypothesis preserves the demands of the retained triangle and of
every surviving edge label. Since each link end has its own private
vertices, the capacity reductions at a shared port add exactly as
in the simultaneous construction. An isolated port of residual
capacity zero has no positive-demand link left and needs no further
reduction. In every final augmented parent law, saturation at the
retained private vertex $A$ forces the recorded load frequencies, as
in Claim~\ref{cl:treeglue}. Thus the earlier list is compatible with
the choices at all later links, even if some share its port. The
recorded data together with those supplied by induction give the family.
\end{claimproof}

It remains to identify the possible vectors of odd-load probabilities.

For a sampled matching write $T_e=|M\cap L_e|$ and set
$h_e=k\Pr(T_e\text{ odd})$. Define the integer
$N=f(W)+|F|-2|M\cap(E_H(W)\cup F)|-\sum_{e\in A(W)}T_e$.
As in the single-link proof, this is the sum of the unused capacities
on $W$, $|M\cap(\delta_H(W)\setminus F)|$ and $|F\setminus M|$.
Each link at $W$ has exactly one end there, which accounts for its
single term $T_e$. In particular $N\ge0$. Put
$P=\{e\in A(W):T_e\text{ is odd}\}$. Adding $|P\mathbin{\triangle}D|$
to $N$ gives an integer of parity $f(W)+|F|+|D|$, since
$\sum_{e\in A(W)}T_e\equiv|P|$ and $|P\mathbin{\triangle}D|
\equiv|P|+|D|\pmod2$. Thus the sum is at least one whenever
$f(W)+|F|+|D|$ is odd. A link outside $D$ contributes to
$|P\mathbin{\triangle}D|$ with probability $h_e/k$, and a link in
$D$ with probability $(k-h_e)/k$. Also $\mathbb E N=s_H(W,F)/k$.
Taking expectations and multiplying by $k$ gives the required \hyperlink{test-piece}{piece inequality}.
On link $e$, the quantity
$|I\mathbin{\triangle}(M\cap L_e)|$ has parity $|I|+T_e$ and
expectation $(m_e+k|I|-2w(I))/k$. Bounding it below by the indicator
that it is odd gives the corresponding \hyperlink{test-label}{label inequality}. Finally,
$\Pr(T_e\text{ odd})\le\mathbb{E}[T_e]$ gives the upper bound by
$m_e$.

For integral signatures satisfying the congruences,
Claim~\ref{cl:jointcuts} gives feasibility at every augmented piece.
By Claim~\ref{cl:linkmatrix} each link has a row--label matrix, so
Claim~\ref{cl:treeglue} realizes all canonical lists at once.

For rational $h$ in the displayed system, take $q$ to be twice a
common denominator of its coordinates. Keep $G$ and $f$ fixed and
replace $(k,w,h)$ by $(qk,qw,qh)$. The new total on $L_e$ is
$(qw)(L_e)=qm_e$, so $0\le qh_e\le\min\{qk,qm_e\}$ and
$qh_e\equiv qm_e\pmod2$ since both are even.
The box and degree bounds scale by $q$, as does $s_H(W,F)$ by its
definition. In the \hyperlink{test-piece}{piece inequalities} the other terms become $qh_e$ or
$q(k-h_e)$ and the right side becomes $qk$. In each \hyperlink{test-label}{label inequality}
the left side becomes $q(m_e+k|I|-2w(I))$, while the right side at
threshold $qk$ is $qh_e$ for even $|I|$ and $qk-qh_e$ for odd $|I|$.
Thus the scaled data satisfy the integral-signature criterion.
It gives a law on the original $\mathcal M_f(G)$ realizing lists of
length $qk$ and total $qm_e$ with exactly $qh_e$ odd entries on link
$e$. The edge marginal of $a$ is $qw_a/(qk)=w_a/k$, and the
probability of odd load on $e$ is $qh_e/(qk)=h_e/k$.
Finally, the stated inequalities at fixed $(k,w)$ define a bounded
rational polytope. Every point of a nonempty such polytope is a
convex combination of rational vertices. Mixing the corresponding
matching laws with the same coefficients preserves all edge marginals
and yields the required odd-load probabilities. This constructs a
fractional colouring from every point of the region. Conversely, any
fractional colouring yields a point by necessity, proving the stated
criterion for nonemptiness.
\end{theoremproof}

The next consequence illustrates why the inequalities coupling
different links are needed.
\begin{corollary}\label{cor:path}
Double each edge of a three-vertex path and take $f\equiv2$, $w=\mathbf1$
and $k=2$. With the two parallel classes as links, the fractional
odd-load region is $\{(t,t):0\le t\le2\}$. The integral colourings
realize exactly $(0,0)$ and $(2,2)$.
\end{corollary}
\begin{proof}
Write $T_1,T_2$ for the two loads. The middle vertex has capacity
two, so $T_1+T_2\le2$. Each of its four edges has marginal $1/2$,
so $\mathbb E(T_1+T_2)=2$. The sum is therefore two almost surely.
Consequently $T_1,T_2$ always have the same parity and $h_1=h_2$.
Monochromatic bundles of distinct colours give $(0,0)$, and splitting
each bundle between the two colours gives $(2,2)$. An integral
colouring has an even number of odd rows on each link since its total
load is two. The only even integers between zero and two are zero
and two. For $0\le t\le2$, choosing the second colouring with
probability $t/2$ and then a uniform colour gives $(h_1,h_2)=(t,t)$.
In particular, testing the two links separately would also allow
$(0,2)$, which the middle vertex excludes.
\end{proof}

\section{Proof of Theorem 3}\label{sec:decomposition}

\begin{theoremproof}{thm:idp}

At $k=1$, an integral $w\in P_f(G)$ has all coordinates in $\{0,1\}$.
Its support is an $f$-matching by the degree bounds, and a planar
$1$-graph is itself a matching.
Hence assume $k\ge2$.

For part~\textup{(i)}, take an outerplane embedding. A new vertex can reach every old vertex
through the outer face. We use its spokes to absorb unused capacity.
After this extension the target degrees at the old vertices are exact,
and recording only their parity turns the problem into a cut
decomposition in the plane dual.

Let $G$ have outerplanar simple support and fix an integer $k\ge2$
and an integral $w\in kP_f(G)$. If necessary, adjoin isolated vertices of capacity
zero to bring the order of $G$ to at least three.
Draw the simple support with its vertices on a circle and its edges
as noncrossing chords. For disconnected support we may concatenate
the circular orders of its components. Add the missing polygon sides
and triangulate each remaining face inside the polygon. This produces
a maximal outerplane graph on the same vertex set.
On each new polygon side or diagonal put a single label of demand
zero. Denote the resulting multigraph by $G_0$ and the extended
demand vector again by $w$. The original fractional law extends by
omitting those labels. Write $s(v)=kf(v)-w(\delta_{G_0}(v))$.
The degree bounds imply that $s(v)$ is a nonnegative integer.
Place $z$ outside the polygon. From $z$ to every $v$ draw one
zero-demand edge and $s(v)$ unit-demand edges. Use $q=w$ on $G_0$.
Even a saturated vertex retains its adjacency to $z$ through the
zero-demand spoke. Write $H$ for this plane multigraph,
$q$ for its extended demands and $D$ for its plane dual. In drawing
parallel copies we place them alongside their representative edge.

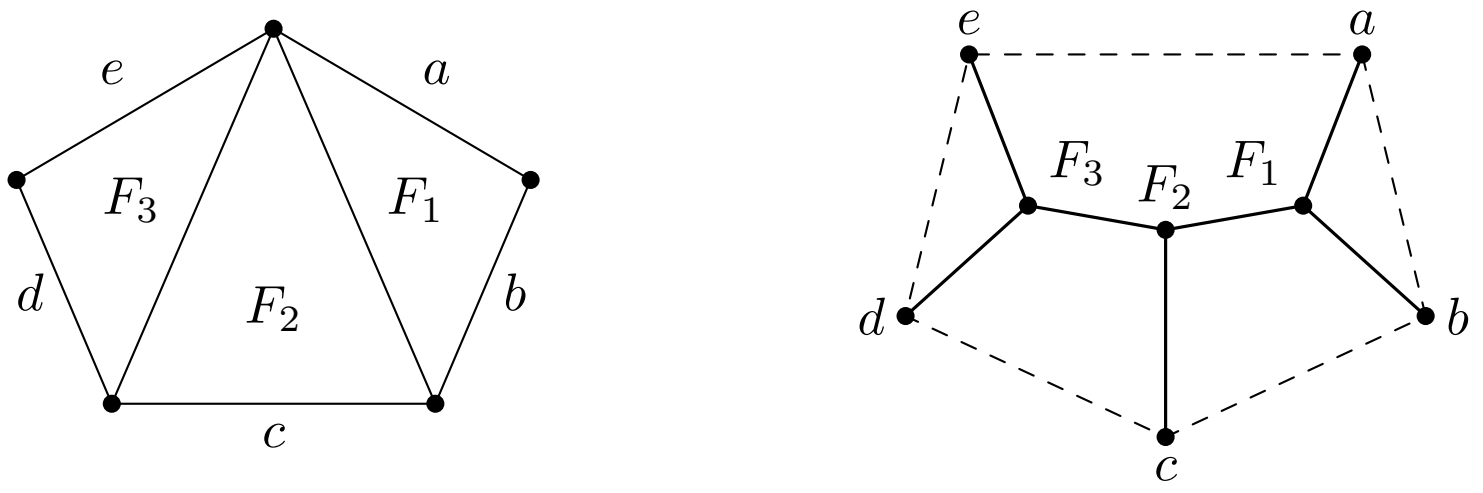
\begin{figure}[htbp]
\centering
\begin{tikzpicture}[font=\small, line cap=round, line join=round]
  \begin{scope}
    \coordinate (p) at (0,1.35);
    \coordinate (q) at (1.7,.35);
    \coordinate (r) at (1.07,-1.13);
    \coordinate (s) at (-1.07,-1.13);
    \coordinate (t) at (-1.7,.35);
    \draw (p)--node[above right] {$a$} (q)--node[right] {$b$} (r)
          --node[below] {$c$} (s)--node[left] {$d$} (t)--node[above left] {$e$} (p);
    \draw (r)--(p)--(s);
    \foreach \v in {p,q,r,s,t} \fill (\v) circle (1.7pt);
    \node at (.94,.22) {$F_1$};
    \node at (0,-.50) {$F_2$};
    \node at (-.94,.22) {$F_3$};
  \end{scope}
  \begin{scope}[xshift=5.9cm]
    \coordinate (a) at (1.3,1.18);
    \coordinate (b) at (1.72,-.55);
    \coordinate (c) at (0,-1.35);
    \coordinate (d) at (-1.72,-.55);
    \coordinate (e) at (-1.3,1.18);
    \coordinate (f1) at (.91,.18);
    \coordinate (f2) at (0,.02);
    \coordinate (f3) at (-.91,.18);
    \draw[dashed] (a)--(b)--(c)--(d)--(e)--cycle;
    \draw[semithick] (a)--(f1)--(b) (f1)--(f2)--(f3)
                     (f2)--(c) (d)--(f3)--(e);
    \foreach \v/\pos in {a/above,b/right,c/below,d/left,e/above}
      \fill (\v) circle (1.7pt) node[\pos] {$\v$};
    \foreach \v/\num/\pos in {f1/1/above left,f2/2/above,f3/3/above right}
      \fill (\v) circle (1.7pt) node[\pos] {$F_{\num}$};
  \end{scope}
\end{tikzpicture}
\caption{A triangulated pentagon (left) and the dual of its cone (right).
Each polygon side labels the exterior cone face incident with that side.
These five faces are the leaves of the solid tree and form the dashed cycle.}
\label{fig:halin}
\end{figure}

\begin{claim}\label{cl:outerdual}
For the cone $H$ just constructed, $q(\delta_H(v))=kf(v)$ at every
$v\ne z$. Its plane dual $D$ is simple and its cut polytope is normal
with respect to the homogeneous cut lattice.
\end{claim}
\begin{claimproof}
At each $v\ne z$, the old edges have total demand $w(\delta_{G_0}(v))$
and the spokes have total demand $s(v)$. Their sum is $kf(v)$ by the
definition of $s(v)$.
Before inserting parallel copies, the dual of the cone over the
triangulated polygon is a Halin graph (Figure~\ref{fig:halin}). The inner triangles
are the vertices of the weak dual of the polygon. This dual is a
tree. Each diagonal separates two subpolygons, so every weak-dual
edge is a bridge, and the triangles are connected by adjacency
across their shared diagonals. Attach a leaf
to this tree for each polygon side, at its incident triangle. Each
inner triangle now has degree three. The leaves are the exterior
triangular faces incident with $z$. The spokes retained at every
vertex give these faces one leaf per polygon side. There are at least
three sides, so joining the leaves in circular order adds a simple
cycle whose edges are distinct from the tree edges. The resulting
Halin graph is therefore simple and has treewidth three by Wimer's
theorem~\cite[Theorem~85]{Bodlaender}. Each new digon
subdivides the corresponding dual edge, so $D$ is a
subdivision of that simple Halin graph. Given a tree decomposition
before an edge $uv$ is subdivided by $a$, attach the bag $\{u,v,a\}$
to a bag containing $u,v$. This covers both new edges and preserves
the connectedness of the bags containing any fixed vertex. The new
bag has size three, so the width is still at most three. Repetition gives
$\operatorname{tw}(D)\le3$.

For a simple graph $D$, let $\operatorname{CUT}(D)$ be the convex hull
of all its cut vectors, including the zero vector. Its homogeneous
cut lattice $\Lambda_D$ is generated over $\mathbb Z$ by the vectors
$(\mathbf1_Q,1)$ for cuts $Q$ of $D$. Normality means that whenever
$k$ is a positive integer, $x\in k\operatorname{CUT}(D)$ and
$(x,k)\in\Lambda_D$, one can express $x$ as a sum of $k$ cut vectors.
A graph of treewidth
at most three is a subgraph of a $3$-tree, obtained from $K_4$ by
successively gluing copies of $K_4$ along triangles. For the base case,
let $x\in k\operatorname{CUT}(K_4)$ with $(x,k)\in\Lambda_{K_4}$.
Label the vertices $0,1,2,3$, fix $0$ on side zero and encode each
cut by the subset of $\{1,2,3\}$ on side one. In a fractional decomposition
of total weight $k$, the singleton and pair inclusion totals are
$a_i=x_{0i}$ and $b_{ij}=(a_i+a_j-x_{ij})/2$. Indeed,
$x_{ij}$ counts the weight of rows containing exactly one of $i,j$.
Each cut meets triangle $0ij$ evenly, hence so does every integral
combination of cut vectors modulo two. This proves $b_{ij}\in\mathbb Z$.
If $h$ is the weight of the triple, the exact pair, singleton and empty
counts are $b_{ij}-h$, $a_i-b_{ij}-b_{i\ell}+h$ (distinct $i,j,\ell$)
and $k-\sum_i a_i+\sum_{i<j}b_{ij}-h$, respectively.
These formulas follow by subtracting the weights of strict supersets.
Nonnegativity of all eight weights, including $h$ itself, imposes only
upper and lower bounds on $h$ with integral right-hand sides. Their
interval is nonempty by fractional feasibility. Choose an integer in
it and take each subset with its resulting integral multiplicity.
The multiplicities sum to $k$, have singleton totals $a_i$ and pair
totals $b_{ij}$, and hence give the original coordinate
$x_{ij}=a_i+a_j-2b_{ij}$ on every edge not incident with $0$.
The coordinates at $0$ are $a_i$ by construction.
Sturmfels and Sullivant~\cite[Theorem~2.1]{SS} describe cut ideals
under clique sums. For normality we use Ohsugi's result~\cite[Theorem~3.2]{Ohsugi} that gluing two graphs with normal cut
polytopes along a triangle preserves normality. This is a $2$-sum
in his terminology. Induction gives normality
for the containing $3$-tree. Ohsugi's Corollary~2.4~\cite{Ohsugi}
then gives normality for $D$, since deleting the vertices and edges
outside a subgraph is a minor operation.
\end{claimproof}

For an even set of vertices $T$, a $T$-join is an edge set whose
odd-degree vertices are precisely the members of $T$. In the cone
$H$, take the vertices $v\ne z$ with $f(v)$ odd, and include $z$
if necessary to make $|T|$ even.

\begin{claim}\label{cl:outerjoins}
For this choice of $T$, the cone $H$ has $k$ $T$-joins in which
each label $a$ occurs exactly $q_a$ times.
\end{claim}
\begin{claimproof}
Since $H$ is connected, pairing the vertices of $T$ and taking the
symmetric difference of paths between paired vertices gives a
$T$-join $J$. At each internal vertex of a path the path contributes
two incidences, and taking symmetric differences adds degrees modulo
two. Thus precisely the paired endpoints have odd degree. Identify
each primal edge with its dual. Set $x_a=q_a$ for $a\notin J$ and
$x_a=k-q_a$ for $a\in J$.

To verify $(x,k)\in\Lambda_D$, consider a simple cycle $C$ of $D$
and write its primal bond as $\delta_H(U)$ with $z\notin U$.
Summing the degrees of $J$ on $U$ counts internal edges twice, so
$|C\cap J|\equiv|T\cap U|\equiv f(U)\pmod2$. The corresponding
sum of $q$-weighted degrees gives $q(C)=kf(U)-2w(E_{G_0}(U))$.
On an edge of $J$, switching changes $q_a$ by $k-2q_a$, which has
the parity of $k$. Hence $x(C)\equiv q(C)+k|C\cap J|\equiv0\pmod2$.
The symmetric difference of two paths with the same ends is a union
of edge-disjoint cycles. The cycle congruences therefore make the sum
of $x$ modulo two along a path from a fixed dual vertex depend only
on its endpoint. Colour each dual vertex by this residue. The two
residues differ across an edge $a$ precisely when $x_a$ is odd, so
the resulting cut has incidence vector $c\equiv x\pmod2$. For a dual edge
$uv$, adding the lifted singleton cuts at $u,v$ and subtracting the
lifted cuts at $\{u,v\}$ and $\varnothing$ gives
$(2\mathbf e_{uv},0)$, since $D$ is simple. Every coordinate of
$x-c$ is even, so $(x-c,0)$ is an integral combination of these
vectors. Adding $(c,1)+(k-1)(0,1)$ therefore
puts $(x,k)$ in $\Lambda_D$.

Since $D$ is planar, it has no $K_5$ minor. The
Barahona--Mahjoub description~\cite{BM} says that besides the box
bounds, membership in $k\operatorname{CUT}(D)$ follows from
\[
   \sum_{a\in C\setminus A}x_a+\sum_{a\in A}(k-x_a)\ge k
   \qquad(C\text{ a cycle},\ A\subseteq C,\ |A|\text{ odd}).
\]
The box bounds follow from $0\le q_a\le k$. For a cycle $C$ write
$C=\delta_H(U)$ with $z\notin U$, and put
$I=A\mathbin{\triangle}(J\cap C)$.
Switching replaces $q_a$ by $k-q_a$ on $J\cap C$, so it interchanges
the two possible summands on exactly those edges. The left side is
therefore the same expression in $q$ with selection $I$. Since
$|I|\equiv |A|+|J\cap C|\equiv1+f(U)\pmod2$, the sum $f(U)+|I|$
is odd. If $I$ contains a zero-demand spoke, this
spoke alone contributes $k$. Otherwise put $F=I\cap E(G_0)$
and let $p$ count the selected unit-demand spokes. An unselected
unit spoke contributes one, whereas a selected unit spoke contributes
$k-1$. Thus the cut expression is $b+p(k-2)$, where
\[
 \begin{split}
 b&=\sum_{v\in U}s(v)+
       \sum_{a\in\delta_{G_0}(U)\setminus F}w_a+
       \sum_{a\in F}(k-w_a)\\
  &= k(f(U)+|F|)-2w(E_{G_0}(U))-2w(F).
 \end{split}
\]
If $p$ is even, $f(U)+|F|$ is odd, so $b\ge k$ by the
\hyperlink{test-blossom}{blossom inequality} for $w/k$ on $G_0$. If $p$ is odd,
$f(U)+|F|$ is even and the second expression for $b$ is even.
Every summand in the first expression is nonnegative. Moreover,
all $p$ selected unit spokes run from $U$ to $z$, giving
$b\ge\sum_{v\in U}s(v)\ge p\ge1$.
Thus $b\ge2$, and $p\ge1$ gives $b+p(k-2)\ge2+(k-2)=k$.

By Claim~\ref{cl:outerdual}, there are $k$ cuts of $D$ with sum $x$.
Each cut of the dual gives an even subgraph of $H$, since the incident
faces around a primal vertex change sides an even number of times.
Write $C_1,\ldots,C_k$ for these even edge sets. Each
$J_i=C_i\mathbin{\triangle}J$ has odd-degree set $T$. The number
of $J_i$ containing $a$ is $x_a$ for $a\notin J$ and $k-x_a$
for $a\in J$, giving $\sum_i\mathbf1_{J_i}=q$.
\end{claimproof}

The dual construction controls the number of occurrences of each
label. To recover vertex capacities, we also need to control how
those occurrences are distributed among the $k$ joins. The exchange
below works in any loopless multigraph.

\begin{claim}\label{cl:outerbalance}
Let $H$ be a loopless multigraph, $T\subseteq V(H)$ an even set, and
$q$ the sum of the incidence vectors of $k\ge2$ $T$-joins. There is
such a list in which any two join degrees at the same vertex differ
by at most two. In particular, if $q(\delta_H(v))=kb_v$ for an
integer $b_v\equiv\mathbf1_{\{v\in T\}}\pmod2$, then every join in
this list has degree $b_v$ at $v$.
\end{claim}
\begin{claimproof}
The family of lists of $T$-joins with total incidence vector $q$ is
finite and nonempty. Choose one minimizing
$\Phi=\sum_{v\in V(H)}\sum_{i=1}^k d_{J_i}(v)^2$, including every
vertex of $H$ in this sum.
Consider two joins, red and blue, and set aside their common edges.
At each vertex, pair red and blue incidences of exclusive edges until
only one colour remains. The number of unpaired ends at $v$ is then
$|d_{\mathrm{red}}(v)-d_{\mathrm{blue}}(v)|$, which is even because the two edge sets
are $T$-joins. Following the pairs decomposes the exclusive edges
into alternating circuits and trails with two unpaired ends. To see
the decomposition, use one auxiliary vertex for each exclusive edge
and join two such vertices when their incidences have been paired.
Each auxiliary vertex has degree at most two. Path components trace
the trails, including a single edge with two unpaired ends, and cycle
components trace the circuits.

Representing each trail with unpaired ends by an edge between its
endpoints gives a multigraph with all degrees even. Its edges
decompose into simple cycles, with loops and digons counted as cycles
of lengths one and two. If the join degrees differ by at least four
at $v$, take a cycle through $v$ in this decomposition and interchange
colours along its trails. Paired incidences cancel. At each cycle
vertex let $a$ and $b$ be the local majority- and minority-colour
degrees, respectively. Both unpaired ends used by the cycle at this
vertex have its majority colour, also when they are the two ends of a
loop. Internal visits of the trails, even at a cycle vertex, use a
paired red and blue incidence and contribute no net change. Thus
$(a,b)$ changes to $(a-2,b+2)$ with $a\ge b+2$, preserving both
parities. The change in their contribution to $\Phi$ is
$(a-2)^2+(b+2)^2-a^2-b^2=-4(a-b-2)$.
It is nonpositive at every cycle vertex and strictly negative at $v$.
Only exclusive edges change colour, so the new joins are still sets and
their total incidence vector is still $q$. This contradicts minimality.

The argument applies to every pair of joins. At a vertex with
average degree $b_v$ of the prescribed parity, a degree below $b_v$
is at most $b_v-2$ and forces some degree above $b_v$, hence at least
$b_v+2$. The resulting difference of at least four is impossible.
Since the average is $b_v$, every join degree there equals $b_v$.
\end{claimproof}

The balancing step can also be deduced from the even, balanced
edge-colouring theorem of Erzurumluo\u{g}lu and Rodger~\cite[Theorem~1]{ER}.
Insert a private midpoint in each label $a$ and replace each half by
$q_a$ parallel copies. For each occurrence of $a$ in a join, give
one copy of each half that join's colour. Join every $t\in T$ to one
new vertex by $k$ edges, one of each colour. Each colour now has even
degree at every vertex, including the new vertex since $|T|$ is even.
Within every parallel class the colour multiplicities differ by at
most one. The cited theorem gives a colouring with these two properties
and with colour degrees differing by at most two at each vertex.
Balance forces exactly one edge of each colour in each added bundle
of size $k$, and at most one in each half-label since $q_a\le k$.
Even degree at the midpoint forces the two halves to occur together.
Project back to the labels and delete the added edges. This preserves
the count of each label and subtracts the same degree, one, from
each colour at each terminal, giving the claimed balance.

We can now finish part~\textup{(i)}. The joins of
Claim~\ref{cl:outerjoins} have total degree $kf(v)$
at every old vertex, and their degrees there have the parity of $f(v)$.
Claim~\ref{cl:outerbalance} makes every join degree equal to $f(v)$
while retaining the label counts. Delete the spokes and the added
zero-demand labels. No remaining degree exceeds $f(v)$, and every
original label $a$ still occurs in exactly $w_a$ joins. Their
restrictions therefore decompose $w$ into $k$ $f$-matchings of $G$.

For \textup{(ii)} and \textup{(iii)}, Theorem~\ref{thm:tree} gives
fractionally feasible augmented pieces and a row--label matrix on
each link for the prescribed lists. In \textup{(ii)}, attaching a
private triangle at a single port preserves outerplanarity. In an
outerplane embedding draw it in a small outer-face corner at that
port. Repeating this operation and omitting any edges of multiplicity
zero gives an outerplane drawing of the augmented simple support.
Part~\textup{(i)} therefore decomposes each
augmented piece. Gluing these decompositions by Theorem~\ref{thm:tree}
proves \textup{(ii)}.

For part~\textup{(iii)}, we derive a consequence of Gijswijt's theorem
by splitting the root of each piece into two vertices.

\begin{claim}\label{cl:nearbip}
If deleting a vertex $r$ of a loopless multigraph $H$ leaves a
bipartite graph, then $P_f(H)$ has the integer decomposition
property for every nonnegative integral capacity vector $f$.
\end{claim}
\begin{claimproof}
We use Gijswijt's theorem~\cite[Theorem~1 and Section~4.3]{Gijswijt}.
Let $A$ be the unsigned incidence matrix of $H$, with one column per
edge. For a bipartition $X,Y$ of $H-r$, write $a^\top$ for the
indicator row of the edges from $r$ to $Y$. Subtracting $a^\top$ from
the row of $r$ gives a matrix $\widetilde A$. Stacking $a^\top$ below
it splits $r$ into two vertices. Place the one adjacent to $X$ in the
part containing $Y$, and the one adjacent to $Y$ in the part containing
$X$. Multiplying the rows of one part by $-1$ gives a directed
incidence matrix. In any square submatrix, either a column has at
most one nonzero entry, permitting determinant expansion, or every
column sums to zero and the determinant vanishes. Induction on the
order of the submatrix proves total unimodularity. Changing row signs back
preserves total unimodularity, and duplicate columns for parallel
edges cause no problem.

Appending $I$ and $-I$ to $\widetilde A$ gives a matrix $B$ for which
$\binom{B}{a^\top}$ is still totally unimodular. Indeed, expanding any
square minor along an added coordinate row reduces its determinant to
zero or to a signed minor of smaller order. Let $c$ be the unit vector
of the root row of $B$, and let $b$ be the concatenation of $f$,
$\mathbf1$ and $\mathbf0$. Then $(B+ca^\top)x\le b$ restores the
original row of $r$ and imposes exactly $Ax\le f$ and $0\le x\le1$.
Gijswijt's theorem gives integer decomposition of
the integer hull for this nearly totally unimodular system with any
integral right-hand side. Here the integer feasible points are exactly
the incidence vectors of $f$-matchings, so the integer hull is $P_f(H)$.
\end{claimproof}

In \textup{(iii)}, removing the common root leaves
the bipartite graph $H_z-r_z$ and disjoint pairs of private vertices
with their $AB$ edges, possibly of multiplicity zero.
The residual capacities are nonnegative, so Claim~\ref{cl:nearbip}
applies even if the root has capacity zero. The integral gluing
criterion of Theorem~\ref{thm:tree} realizes all prescribed lists at once.
For an arbitrary $w\in kP_f(G)$ integral, Claim~\ref{cl:simultaneous}
supplies such lists, giving integer decomposition in \textup{(iii)}.
For a prescribed integral signature with the stated congruences,
Theorem~\ref{thm:tree} gives the fractional feasibility of its
canonical lists, to which the same integral gluing argument applies.

It remains to prove \textup{(iv)}. A $T$-cut is a cut $\delta(U)$ with $|U\cap T|$ odd. We use
Guenin's reduction~\cite[Section~2]{Guenin} at the same threshold
$k$ as the desired colouring (see also~\cite[Introduction]{DKK}).

\begin{claim}\label{cl:planarpacking}
Fix $k\ge2$ and assume that every planar $k$-graph has a proper
$k$-edge-colouring. Let $P$ be a loopless plane multigraph and $T$
an even subset of its vertices. If every $T$-cut has at least $k$
edges and its size is congruent to $k$ modulo two, then $P$ contains $k$
edge-disjoint $T$-joins.
\end{claim}
\begin{claimproof}
Assume the planar $k$-graph assertion at the given $k$ and choose a
counterexample $(P,T)$ minimizing $|V(P)|+|E(P)|$. If $T$ is empty
we may take all $k$ joins empty. Each component $C$ meets $T$ evenly,
since otherwise $\delta_P(V(C))$ would be a $T$-cut of size zero.
Any cut of $C$ with an odd number of terminals on one side is also
a $T$-cut of $P$ of the same size. Thus each component satisfies the
hypotheses with terminals $T\cap V(C)$. If there were more than one
component, minimality would give $k$ joins in each. Taking unions
colour by colour would give a packing in $P$. Hence $P$ is connected
and $T$ is nonempty.

Suppose a $T$-cut $\delta_P(U)$ of size $k$ has at least two vertices on each shore.
Each shore is connected. Indeed, a disconnected shore has a component
with an odd number of terminals, and its boundary is strictly smaller
than $k$ because each other component has an edge to the opposite shore.
Contract $U$ to a single vertex $u^*$ and discard loops, using
$(T\setminus U)\cup\{u^*\}$ as the new terminal set. Similarly
contract the opposite shore in a second copy. Contracting a connected
shore preserves planarity, for one may contract a spanning tree of
that shore and discard the resulting loops. Replacing an odd number
of terminals by one preserves the parity on either side of every cut
in the contracted graph. Each of its terminal cuts therefore lifts
to a $T$-cut of $P$ of the same size. Both contractions have fewer
vertices and no more edges, so minimality gives a packing in each.
At the contracted terminal every join uses an odd, hence positive,
number of incident edges. Exactly $k$ such edges are available for
$k$ disjoint joins. Each join must therefore use exactly one, and
every cut edge occurs. Pair joins from opposite contractions by this
edge label. In each pair keep the edges internal to either shore and
one copy of the common cut edge. Each original vertex has exactly its
join incidences from the contraction in which it was retained.
Different pairs are disjoint inside the shores and have different cut
edges. We have obtained a packing in $P$, a contradiction. It follows
from the parity hypothesis that every $T$-cut with at least two
vertices on each shore has size at least $k+2$.

If all vertices are terminals of degree $k$, then the $T$-cuts are
precisely the cuts with an odd shore. The graph $P$ is a planar
$k$-graph, so it has a proper $k$-edge-colouring by hypothesis.
Each colour then has degree one at every vertex, giving $k$ disjoint
$T$-joins. Otherwise choose a nonterminal $v$, or a terminal $v$
whose degree differs from $k$. In the latter case its singleton cut
has size at least $k$ and has the parity of $k$, so $d_P(v)\ge k+2$.
Since $P$ is connected and has at least two terminals, $v$ has a neighbour.

First suppose $v$ has at least two distinct neighbours. Somewhere in
the cyclic order at $v$, consecutive edges $uv,vw$ have distinct
opposite ends $u,w$. Delete these two edges and add a labelled edge
$uw$, drawing it along the two old edges through the corner between
them. This preserves planarity and creates no loop. A cut loses two
edges if it separates $v$ from both $u,w$, and otherwise its size is
unchanged. Of cuts losing two edges, the only possible singleton
shore is $\{v\}$, since the opposite shore contains the distinct
vertices $u,w$. If $\{v\}$ defines a $T$-cut, its size was at least
$k+2$ by the choice of $v$. Every affected cut with at least two
vertices on each shore also had size at least $k+2$ if it was a
$T$-cut. Thus all required bounds and parities persist. The modified
graph has one fewer edge. In a packing obtained by minimality, at
most one join uses the new edge. Replace it in that join by $uv,vw$.
The degrees at $u,w$ are preserved and the degree at $v$ increases by
two, so terminal parities and disjointness are preserved.

It remains to consider a vertex $v$ with just one neighbour $u$.
If $v\notin T$, delete $v$ and its incident edges. Every terminal
cut of the smaller graph extends to one of $P$ of the same size by
placing $v$ on the side containing $u$. A packing there is already
a packing in $P$, with join degree zero at $v$. If $v\in T$, all its
at least $k+2$ incident edges join it to $u$, so $d_P(u)\ge k+2$ as
well. Delete two copies of $uv$. Affected cuts lose two edges.
Any affected singleton shore is $\{u\}$ or $\{v\}$, and each has
degree at least $k+2$ before deletion. All other affected $T$-cuts
have the same lower bound by the nonsingleton case. Minimality again
gives a packing and the two deleted edges can be left unused. Every
case contradicts the choice of $P$.
\end{claimproof}

In order to use this packing result, we need to recover the number of
uses of each original label from edge-disjoint joins. The two private
vertices on the path below force its outer segments to be used together.

\begin{claim}\label{cl:cofacial}
Let $G$ be connected with planar simple support, $f$ a nonnegative
integral capacity vector, $k\ge2$ an integer and $w\in kP_f(G)$
integral with cofacial slack. There are a plane multigraph $H$ and
an even set $T\subseteq V(H)$ such that each $T$-cut has at least $k$
edges and its size is congruent to $k$ modulo two. Any packing of $k$ edge-disjoint
$T$-joins in $H$ yields an integral $k$-colouring of $(G,f,w)$.
\end{claim}
\begin{claimproof}
Choose a plane embedding of the simple support witnessing cofacial
slack. Place $z$ in the common face, or in any face if all slacks
vanish. If $|V(G)|=1$, draw the spokes from $z$ to the sole vertex
$v$ as a bundle of size $s_k(v)$. Otherwise choose one corner on
the facial boundary walk for each positive-slack vertex $v$. Regard
the face as a disk whose boundary records this walk, with a separate
occurrence for each visit to a vertex. Spokes from an interior point
to the chosen corners have disjoint interiors. Identifying repeated
boundary vertices preserves this drawing. Use $s_k(v)$ parallel spokes
in the chosen corner at $v$. Restore the original parallel
edges alongside their representatives.
For each label $a=uv$, replace its edge by a path $u,x_a,y_a,v$
with successive bundle sizes $w_a,k-w_a,w_a$. Draw the bundles
along the replaced edge, omitting bundles of size zero. The resulting
multigraph $H$ is plane. Put $B=H-z$ and let $g$ agree with $f$ on
old vertices and equal one at each private vertex $x_a,y_a$. An old
vertex $v$ has degree $w(\delta_G(v))+s_k(v)=kf(v)$ in $H$.
Each private vertex has degree $w_a+(k-w_a)=k$. Thus
$d_H(v)=kg(v)$ for each $v\ne z$, including vertices of capacity zero.

To see why the cut bound survives the replacement, sample an
$f$-matching of $G$ with marginals $w/k$. Whenever $a$ is used,
choose one edge uniformly from each outer bundle of its path.
Otherwise choose one uniformly from the middle bundle. Each edge
in a nonempty outer bundle has marginal $(w_a/k)/w_a=1/k$, and
each edge in a nonempty middle bundle has marginal
$((k-w_a)/k)/(k-w_a)=1/k$. At $w_a=0$ only the middle choice occurs,
and at $w_a=k$ only the outer choice occurs. Each private vertex has
degree one and every old vertex has its original sampled degree.
This gives a random $g$-matching of $B$.

Let $T$ contain the vertices $v\ne z$ with $g(v)$ odd, and include
$z$ if needed to make $|T|$ even. For a $T$-cut take the shore
$U$ omitting $z$, so $g(U)$ is odd. The random matching on $B$
uses at most $\lfloor g(U)/2\rfloor$ edges internal to $U$, since
each of these edges uses two units of capacity there. Their expected
number is $|E_B(U)|/k$. All edges of $H$ internal to $U$ also belong
to $B$. It follows that $|E_B(U)|\le k\lfloor g(U)/2\rfloor$.
The degree sum in $H$ gives $|\delta_H(U)|=kg(U)-2|E_B(U)|$.
As $g(U)$ is odd, subtracting at most $2k\lfloor g(U)/2\rfloor$
leaves at least $k$. The cut size is also congruent to $k$ modulo two.
In particular,
even if some bundles vanish, each component of $H$ meets $T$ evenly,
since a component meeting $T$ oddly would give a $T$-cut of size zero.

Now suppose a packing of $k$ edge-disjoint $T$-joins in $H$ is
given.
At every $v\ne z$ the total degree has parity $k\mathbf1_{\{v\in T\}}$.
The same holds at $z$ since the sum of all degrees is even and
$|T\setminus\{z\}|\equiv\mathbf1_{\{z\in T\}}\pmod2$. At every vertex
the sum of the $k$ join degrees has this same parity. Subtracting it
from the total degree shows that the unused edges form an even
subgraph. Add all of them to the first join. Its set of odd-degree
vertices is still $T$ and the $k$ joins now partition $E(H)$.
Apply Claim~\ref{cl:outerbalance} with all label counts equal to one.
The balanced joins still partition $E(H)$, and each has degree $g(v)$ for every
$v\ne z$, since $g(v)$ has the prescribed parity. If a join uses a
middle edge of the path for $a$, this fills both private degrees and
excludes the outer bundles. If it uses no middle edge, degree one at
$x_a$ forces exactly one edge in the first outer bundle and degree one
at $y_a$ forces exactly one in the last. Project the second possibility
to one occurrence of $a$. Its first outer bundle has $w_a$ edges,
each used once, so exactly $w_a$ colours contain $a$. In each colour
projection preserves the number of incidences at the old endpoints.
Deleting its spokes then leaves at most $f(v)$ incidences at each
old vertex $v$. This constructs the required $k$ $f$-matchings.
\end{claimproof}

For the forward implication in \textup{(iv)}, assume that every planar
$k$-graph is $k$-edge-colourable. Work on each connected component of
$G$, restricting the matching law to it. Deleting other components
can only merge faces, and the slack at a retained vertex does not
change. Thus its positive-slack vertices are still cofacial.
Claim~\ref{cl:cofacial} constructs a plane
instance satisfying the cut hypotheses of Claim~\ref{cl:planarpacking}.
The latter gives a packing at this same $k$, which the former projects
to a colouring. Take the union of the component matchings colour by colour.

Conversely, let $Q$ be a planar $k$-graph and set $f\equiv1$,
$w\equiv1$. The vector $w/k$ has degree one at every vertex and
weight at least one on the boundary of every odd-cardinality vertex
set. By Edmonds's perfect matching polytope theorem~\cite{Edmonds},
$w/k$ is a convex combination of perfect matchings. In particular
$w\in kP_1(Q)$, and the slack vanishes everywhere. The cofacial
assertion gives $k$ matchings covering every edge exactly once.
At each vertex of $Q$, the $k$ matchings cover its $k$ incident
edges and each uses at most one. Each matching must therefore use
exactly one. They are perfect matchings and define the asserted
proper $k$-edge-colouring.
\end{theoremproof}

Integer decomposition gives an exact rounding formula, and for unit
demands the fractional bound can be evaluated in terms of degrees and
internal edge counts.
\begin{corollary}\label{cor:rounding}
Suppose each connected component of $G$ has outerplanar simple support
or admits a rooted decomposition as in Theorem~\ref{thm:idp}\textup{(iii)}.
For every feasible integral $w$ we have $K_f(G,w)=\lceil T_f(G,w)\rceil$.
For unit demands and $f>0$ we have $\chi'_f(G)=\max\{\Delta_f(G),\Gamma_f(G)\}$.
These conclusions include every cactus support and every graph for
which each component of the simple support has cyclomatic number
at most two.
\end{corollary}
\begin{proof}
If $w\ne0$ and $T_f(G,w)<\infty$, set $k=\lceil T_f(G,w)\rceil$.
Writing $t=T_f(G,w)>0$, we have $w/t\in P_f(G)$. Since $0\in P_f(G)$
and $t\le k$, the convex combination $(t/k)(w/t)+(1-t/k)0=w/k$
also belongs to $P_f(G)$.
On each component Theorem~\ref{thm:idp} gives $k$ matchings for the
restricted demands. Taking their unions colour by colour gives
$K_f(G,w)\le k$. Conversely, sampling one class uniformly from an
integral $\ell$-colouring gives $w\in\ell P_f(G)$, so $\ell\ge t$
and hence $\ell\ge k$. For $w=0$ both sides vanish.
For the unit-demand formula assume $f>0$ and $E(G)\ne\varnothing$.
In a single colour at most $f(v)$ edges meet $v$. Moreover, for every
$U\subseteq V$ and $M\in\mathcal M_f(G)$,
$2|M\cap E_G(U)|\le\sum_{v\in U}d_M(v)\le f(U)$.
Thus each colour covers at most $\lfloor f(U)/2\rfloor$ internal edges.
Counting the unit demands at each vertex and in each set $U$ with
$f(U)\ge2$ gives $K_f(G,\mathbf1)\ge k_0$, where
$k_0=\max\{\Delta_f(G),\Gamma_f(G)\}$.
If $k_0=1$, the degree bounds make the entire edge set an
$f$-matching. If $k_0\ge2$, use the bounded $f$-matching
description~\cite{Glock}. Claim~\ref{cl:unitboundary} allows
every unit-demand edge to be omitted from boundary selections
at this integer threshold. The remaining odd-capacity inequalities
are exactly $|E_G(U)|\le k_0\lfloor f(U)/2\rfloor$.
Since $f$ is positive, a set of capacity one is a singleton and has no
internal edges. Sets of capacity zero are empty. The degree and box
bounds also hold, so $\mathbf1/k_0\in P_f(G)$. Integer decomposition
gives $K_f(G,\mathbf1)\le k_0$. An edgeless graph has value zero.

For the assertions about graph classes, work in a connected component
$S$ of the simple support. Each nontrivial block of a cactus is an
edge or a cycle. Root its block-cutvertex tree at a block and draw each
new block in an outer-face corner at the cutvertex it shares with the
part already drawn. This preserves an outerplane embedding. An
isolated vertex is outerplanar as well. If the cyclomatic number
$|E(S)|-|V(S)|+1$ is at most one, $S$ is a tree or has just one
cycle and is therefore a cactus. At cyclomatic number two remove
leaves successively. Each removal preserves connectedness of the
remainder and the cyclomatic number. The remaining core has minimum
degree two and $\sum_v(d(v)-2)=2|E|-2|V|=2$. Hence it has one
vertex of degree four or two of degree three, and all other vertices
have degree two. Suppress the maximal paths with degree-two internal
vertices. In the first case the four incidences form two loops.
In the second case the number of edges joining the two remaining
vertices is positive by connectedness and odd by cubicity, since loops
use two incidences. It is therefore one or three.
Thus the core consists of two cycles meeting at a vertex, three paths
with common ends, or two disjoint cycles joined by a path. In the
first two cases deleting a branch vertex leaves a forest, so it can
serve as the root in a one-piece decomposition. The last core is a
cactus. Reattaching the pruned trees creates no cycle, so the same
branch vertex still meets every cycle in the first two cases and the
last component is still a cactus. Restoring parallel labels preserves
the simple support and bipartiteness after root deletion where used.
\end{proof}

Seymour's theorem gives exact rounding for ordinary edge-colourings of
series-parallel multigraphs~\cite{Seymour}. Does $P_f(G)$ have the integer decomposition property for every
nonnegative integral capacity vector $f$ when the simple support of $G$
is $K_4$-minor-free?

The link inequalities give a prescribed-load version for outerplanar pieces.
\begin{corollary}\label{cor:rings}
In a tree of outerplanar pieces at $k\ge2$, every integral $h$ satisfying
the \hyperlink{test-piece}{piece inequalities}, the
\hyperlink{test-label}{label inequalities}, and the bounds and congruences
$0\le h_e\le\min\{k,m_e\}$ and $h_e\equiv m_e\pmod2$ on every link
is realized
with the lists $t(h_e)$, provided the degree and box bounds of
Theorem~\ref{thm:tree} hold.
\end{corollary}
\begin{proof}
The bounds, integrality and congruences in the statement are exactly
the hypotheses under which Theorem~\ref{thm:tree} supplies one
fractional colouring realizing $t(h_e)$ on \emph{every} link $e$.
The entries on each link differ by at most two. Since every piece has outerplanar
simple support, Theorem~\ref{thm:idp}\textup{(ii)} gives one integral
$k$-colouring realizing these same lists and the original demands.
\end{proof}

For example, join a central odd ring at distinct vertices to two
other rings, with the three odd rings pairwise vertex-disjoint before
the links are inserted. The simple support is a cactus, so
Corollary~\ref{cor:rounding} gives $K_f(G,w)=\lceil T_f(G,w)\rceil$
for every feasible integral $w$.
Corollary~\ref{cor:rings} also prescribes the canonical lists on both
links, for arbitrary ring lengths, edge multiplicities and vertex capacities.

The known cases of Seymour's conjecture now yield an unconditional
consequence for cofacial slack.
\begin{corollary}\label{cor:cofacial}
If $G$ has planar simple support and $1\le k\le8$, every integral $w\in kP_f(G)$ with cofacial
slack admits an integral $k$-colouring. In particular, if
$k=\lceil T_f(G,w)\rceil$ lies in this range and the slack is
cofacial at this $k$, then $K_f(G,w)=k$.
\end{corollary}
\begin{proof}
A planar $1$-graph is a matching. Each component of a planar $2$-graph
is a cycle (possibly a digon) and must have even length, since an odd
component would have an odd shore with empty boundary. Alternating
two colours on each even cycle gives the required colouring. At
$k=3$ a bridge with shore $U$ would give
$3|U|=2|E_Q(U)|+1$, so the odd-cut bound excludes bridges.
By the four-colour theorem colour the faces of each connected plane
component with elements of $\mathbb Z_2^2$, adjacent faces receiving
distinct elements. Give an edge the sum of the colours of its two
incident faces. There is no bridge, so the sum is nonzero. Around a
cubic vertex the three face sectors have pairwise different colours,
and their three pairwise sums are distinct. Thus this is a proper
edge-colouring with the three nonzero elements. The cases $k=4,5$
are Guenin's Corollary~1.4~\cite{Guenin}, and the case $k=6$ is
the six-regular colouring theorem of Dvo\v{r}\'ak, Kawarabayashi and
Kr\'al'~\cite[Theorem~2]{DKK}. For $k=7$ use the seven-regular
colouring theorem of Chudnovsky, Edwards, Kawarabayashi and
Seymour~\cite{CEKS}, and for $k=8$ the eight-regular theorem of
Chudnovsky, Edwards and Seymour~\cite{CES}. Theorem~\ref{thm:idp}\textup{(iv)}
applies at each of these fixed values of $k$. If $k=\lceil T_f(G,w)\rceil$
lies in the indicated range, convexity and $0\in P_f(G)$ give
$w\in kP_f(G)$. The resulting integral colouring gives $K_f(G,w)\le k$,
and every integral colouring gives the reverse bound by fractional
feasibility and integrality of its number of colours.
\end{proof}

At $k=2$ the positions of the slack vertices impose no restriction,
even on a nonplanar support. Indeed, form the auxiliary multigraph
$H$ and the terminal set $T$ of Claim~\ref{cl:cofacial} without
requiring a plane drawing. The degree counts and the expectation
bound on internal edges still apply. In particular, every $T$-cut
has at least two edges, so every component meets $T$ evenly. Pair the
terminals within each component and take the symmetric difference of
paths joining the pairs to obtain a $T$-join $J$. All vertices other
than the auxiliary vertex $z$ have even degree in $H$, and $z$ also
has even degree by the handshaking identity. Hence $E(H)\setminus J$
is a second $T$-join. These two joins partition the edges, so
Claim~\ref{cl:outerbalance} and the projection in
Claim~\ref{cl:cofacial} give an integral two-colouring of any integral
$w\in2P_f(G)$. For $3\le k\le8$, which arrangements of positive-slack
vertices on two faces of a plane embedding suffice for an integral
$k$-colouring whenever $w\in kP_f(G)$ is integral?

For two odd rings with unit demands, a factor construction allows
arbitrary prescribed load lists.
Take two disjoint odd rings joined at their roots by $m$ edges, all
demands one. Fix any $k\ge1$ and any nonnegative integers
$t_1,\ldots,t_k$ of sum $m$. On each ring $R$ use cyclic indices
$0,\ldots,n-1$, with root $0$, and write $\mu_i$ for the multiplicity
between $i$ and $i+1$. The residual capacity in colour $p$ is
$u_{ip}=f(i)-\mathbf1_{\{i=0\}}t_p$. Write
$s_i=\sum_p u_{ip}-\mu_{i-1}-\mu_i$ for the surplus at $i$.
If $u_{ip}<0$, the link alone uses more than the available capacity
in colour $p$. If $s_i<0$, the total residual capacity at $i$ cannot
accommodate its incident ring edges. Either condition makes the list
infeasible.
Otherwise form a multigraph $J_R(t)$ on vertices $v_{ip}$ and $z_i$.
Place $\mu_i$ edges between $v_{ip}$ and $v_{i+1,p}$ and $u_{ip}$
edges between $v_{ip}$ and $z_i$. Prescribe degrees
$g(v_{ip})=u_{ip}$ and $g(z_i)=s_i$. A $g$-factor is a spanning
subgraph of these degrees.

Fix either auxiliary graph $J=J_R(t)$. Write $g(X)=\sum_{v\in X}g(v)$
and $E_J(X,Y)$ for the edges between disjoint sets $X,Y$. For
disjoint $S,T\subseteq V(J)$, let $q_g(S,T)$ count the components $C$
of $J-(S\cup T)$ with $g(V(C))+|E_J(V(C),T)|$ odd.
The
\hypertarget{test-factor}{\emph{factor inequalities}} require
\[
 g(S)+\sum_{v\in T}\bigl(d_{J-S}(v)-g(v)\bigr)\ge q_g(S,T)
\]
for every such pair $S,T$.

\begin{proposition}\label{prop:factor}
The list $t$ extends to an integral colouring if and only if
all residual capacities $u_{ip}$ and surpluses $s_i$ are nonnegative
on both rings and both graphs $J_R(t)$ have a $g$-factor. In each
graph the \hyperlink{test-factor}{factor inequalities} characterize
the existence of a $g$-factor whether $g$ is positive or has zero entries.
\end{proposition}
\begin{proof}
Suppose a colouring realizes the list. Permute its colours once so
that the number of link edges in colour $p$ is $t_p$ on both shores.
On a ring let $n_{ip}$ count the colour-$p$ edges from $i$ to $i+1$.
Then $\sum_p n_{ip}=\mu_i$ and $n_{i-1,p}+n_{ip}\le u_{ip}$.
Select $n_{ip}$ of the $\mu_i$ edges from $v_{ip}$ to $v_{i+1,p}$,
and $u_{ip}-n_{i-1,p}-n_{ip}$ of the $u_{ip}$ edges from $v_{ip}$
to $z_i$. The latter numbers lie between zero and $u_{ip}$. Summing
them over $p$ gives $\sum_pu_{ip}-\mu_{i-1}-\mu_i=s_i$, which is the
required degree at $z_i$. At $v_{ip}$ the number selected is precisely
$u_{ip}$. Thus both auxiliary graphs have the required factors.
Conversely, in a factor let $X_i$ count the selected edges between
positions $i$ and $i+1$ over all layers. The degrees at the vertices
$v_{ip}$ sum to $\sum_p u_{ip}$, of which exactly $s_i$ incidences
go to $z_i$. Hence $X_{i-1}+X_i=\mu_{i-1}+\mu_i$. Put
$D_i=X_i-\mu_i$. The recurrence $D_i=-D_{i-1}$ implies
$D_i=(-1)^nD_i=-D_i$ after one complete circuit, since $n$ is odd.
Thus $X_i=\mu_i$ for every $i$. The layer counts on a ring bundle
are nonnegative integers summing to its multiplicity, so we can
partition its original labelled edges in exactly those sizes. The
factor degrees bound the resulting colour-$p$ ring degree by $u_{ip}$.
Use the factors on the two rings with their common indexing by $p$,
and partition the $m$ link edges into sets of sizes $t_1,\ldots,t_k$.
Adding these sets to their colours respects the capacities at both
roots and uses every edge exactly once.

To verify the cut criterion, fix $J=J_R(t)$ and disjoint sets $S,T\subseteq V(J)$.

For necessity, let $N$ be a factor, $\overline N$ its edge complement,
and $R=V(J)\setminus(S\cup T)$. Expand $g(S)$ as the sum of the
$N$-degrees on $S$. Each $N$-edge between $S$ and $T$ cancels the
corresponding incidence in $-\sum_{v\in T}g(v)$. Collecting the
other terms gives the left side of the factor inequality as
$2|E_N(S)|+2|E_{\overline N}(T)|+|E_N(R,S)|+|E_{\overline N}(R,T)|$.
For a component with vertex set $X$ in $J[R]$, counting its $N$-degrees
modulo two gives $g(X)\equiv |E_N(X,S)|+|E_N(X,T)|\pmod2$.
Adding $|E_J(X,T)|$ shows that
$|E_N(X,S)|+|E_{\overline N}(X,T)|$ is odd for every counted component.
Each counted component thus contributes at least one to the last two
terms, and these contributions use disjoint edges. This proves necessity.

Conversely, put $Z=\{v:g(v)=0\}$. The test for $(S',T')$ in $J-Z$
is the test for $(S'\cup Z,T')$ in $J$, since $g(Z)=0$ and the degrees
at $T'$ after deleting the first set, the remaining components and
their edges to $T'$ coincide. Tutte's theorem for positive prescribed
degrees~\cite[Theorem~C]{Tutte} gives a factor in $J-Z$ when it is
nonempty, since every remaining prescribed degree is positive and
all the required inequalities have just been inherited. If $J-Z$ is
empty, take the empty factor. Restoring $Z$ as isolated vertices of
the chosen spanning subgraph gives the required factor in $J$.
\end{proof}

\section{Proof of Theorem 4}\label{sec:hard}

\begin{theoremproof}{thm:hard}

We encode the colour of each edge of a source graph as the unique
zero load on its link. The subdivided edge records the choice at its
two old endpoints, and a triangle forces the link to use either two
edges or none. Thus the bipartite centre can couple the colours of
different links even though each individual load list is fixed.

Fix an integer $k\ge2$ and a finite loopless multigraph $Q$ with at
least one edge.
Replace each labelled $e=uv$ by the path $u,x_e,v$ with a private
vertex $x_e$. The resulting centre has bipartition
$V(Q),\{x_e:e\in E(Q)\}$ and is connected whenever $Q$ is.
For each $e$ add a disjoint triangle on $y_e,a_e,b_e$ with a single
edge on each of $y_ea_e,y_eb_e$ and $k-1$ parallel edges on $a_eb_e$.
Join $x_e$ to $y_e$ by $2k-2$ parallel edges. Give $x_e,y_e$
capacity two, all other vertices capacity one, and every label demand
one. Write $G=G_k(Q)$ for this star of pieces. Its links have distinct
central ports $x_e$ (Figure~\ref{fig:star}).

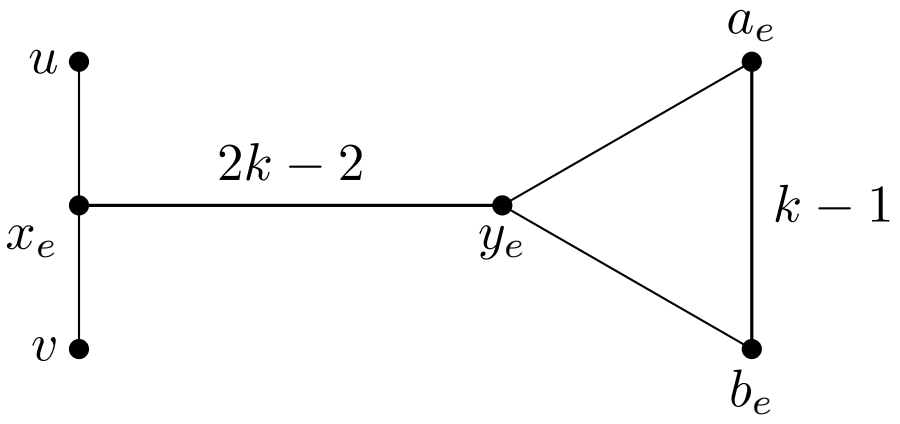
\begin{figure}[htbp]
\centering
\begin{tikzpicture}[font=\small,line cap=round]
  \coordinate (u) at (0,.95);
  \coordinate (x) at (0,0);
  \coordinate (v) at (0,-.95);
  \coordinate (y) at (2.8,0);
  \coordinate (a) at (4.45,.95);
  \coordinate (b) at (4.45,-.95);
  \draw (u)--(x)--(v) (y)--(a) (y)--(b);
  \draw[semithick] (x)--node[above] {$2k-2$} (y);
  \draw[semithick] (a)--node[right] {$k-1$} (b);
  \foreach \v/\pos/\lab in {u/left/u,x/below left/x_e,v/left/v,
                             y/below/y_e,a/above/a_e,b/below/b_e}
    \fill (\v) circle (1.9pt) node[\pos] {$\lab$};
\end{tikzpicture}
\caption{The replacement of one source edge $e=uv$. The path $ux_ev$
belongs to the bipartite centre. Edge labels give bundle sizes, with
unlabelled edges single. The ports $x_e,y_e$ have capacity two and the
other four vertices have capacity one.}
\label{fig:star}
\end{figure}

\begin{claim}\label{cl:hardlift}
At threshold $k$, the star $G_k(Q)$ admits an integral colouring
if and only if $Q$ admits a proper $k$-edge-colouring. Fractional
feasibility is likewise equivalent, and in every fractional colouring
of the star a given link has load zero with probability $1/k$ and
load two otherwise.
\end{claim}
\begin{claimproof}
Suppose first that the star has a fractional $k$-colouring, and let
$M$ have its distribution. An integral colouring induces such a
distribution by choosing one colour uniformly. At any vertex $v$
with $d_G(v)=kf(v)$, linearity of expectation gives
$\mathbb E\,d_M(v)=d_G(v)/k=f(v)$. The nonnegative deficit
$f(v)-d_M(v)$ is therefore zero almost surely. The degrees of $x_e,y_e,a_e,b_e$ are
$2k,2k,k,k$, respectively, so all four are saturated almost surely.
Let $I_e$ indicate the presence of the single edge $y_ea_e$,
let $L_e$ be the link, and let $P_e$ consist of the two path edges.
If $I_e=1$, capacity one at $a_e$ excludes all $a_eb_e$ edges.
Saturation at $b_e$ then forces $y_eb_e$. If $I_e=0$, saturation
at $a_e$ forces one $a_eb_e$ edge, which in turn excludes $y_eb_e$.
Thus the two single triangle edges occur together. Saturation at
$y_e$ gives $|M\cap L_e|=2(1-I_e)$, and saturation at $x_e$ gives
$|M\cap P_e|=2I_e$. The path has exactly two edges, so both are
present when $I_e=1$ and neither is present when $I_e=0$. Since every
vertex of $Q$ has capacity one, $\{e:I_e=1\}$ is a matching of $Q$.
Since $\Pr(I_e=1)=1/k$, this projection has all
required edge marginals. In an integral colouring each single
$y_ea_e$ is used once, so the projected matchings partition $E(Q)$.
In every such distribution a link has load zero exactly when $I_e=1$,
with probability $1/k$, and load two with the remaining probability
$(k-1)/k$.

Conversely, take a random matching of $Q$
with edge marginals $1/k$. If $e$ is present, take its two
path edges and the two edges $y_ea_e,y_eb_e$. If $e$ is absent,
choose one of the $k-1$ edges $a_eb_e$ uniformly and a uniformly
random two-element subset of the $2k-2$ connector edges. The two
path edges and the two single triangle edges have marginal $1/k$.
Conditional on absence of $e$, a given $a_eb_e$ label has probability
$1/(k-1)$ and a given connector label has probability $2/(2k-2)$.
Multiplying each by the probability of absence, $(k-1)/k$, gives
marginal $1/k$ for both types. The subsets used here exist also for
$k=2$, when the connector pair is the entire bundle.
The selected source edges form a matching, and the prescribed
choices give degrees $2,2,1,1$ at the four private vertices.
For the integral lift of a proper $k$-edge-colouring
of $Q$, use the colour of $e$ on the path and on both single
triangle edges. Assign the $k-1$ distinct $a_eb_e$ labels bijectively
to the other colours and partition the $2k-2$ link labels into pairs,
one pair in each of those colours. Thus each label is covered once
and at each original vertex the used colours are those of the proper
source colouring. More generally, given a proper colouring on a
larger palette, one may choose any $k-1$ other colours at each $e$
for this assignment. All vertices used only by this replacement are
private to $e$, so these choices do not conflict at different edges.
\end{claimproof}

\begin{claim}\label{cl:hardvalue}
For every nonempty bridgeless cubic graph $Q$, the fractional
chromatic index of $G_3(Q)$ is three.
\end{claim}
\begin{claimproof}
For odd $|U|$, the identity
$|\delta_Q(U)|=3|U|-2|E_Q(U)|$ shows that $|\delta_Q(U)|$ is odd.
Such a cut cannot be empty, and a cut of size one would consist of
a bridge. Thus
$|\delta_Q(U)|\ge3$, and the vector with every coordinate $1/3$ has degree
sum one at each vertex and sum at least one on each odd cut.
Edmonds's perfect matching polytope theorem~\cite{Edmonds}
expresses it as a convex combination of perfect matchings.
Claim~\ref{cl:hardlift} at $k=3$ therefore gives a fractional
three-colouring of $G_3(Q)$. Conversely, for any fractional weight
$t>0$ covering all unit demands, a port $x_e$ of degree six has
expected degree $6/t$ and capacity two. Hence $t\ge3$. Such a port
exists because the cubic source is nonempty.
\end{claimproof}

The construction of $G_k(Q)$ and Claim~\ref{cl:hardlift} give the
fixed-$k$ representation. For the hardness assertions we take $k=3$
and start from Holyer's NP-complete three-edge-colouring problem for
cubic graphs~\cite{Holyer}.

We first verify the fixed negative instance used to remove bridges
from the source problem. In the Petersen graph write $p_ip_{i+1}$ for
the outer edges, $q_iq_{i+2}$ for the inner edges and $p_iq_i$ for the
spokes, with indices modulo five. For a perfect matching $N$, the
five vertices $p_i$ are covered by its spokes and the two ends of each
of its outer edges. Hence $N$ has one, three or five spokes. With
three spokes, the two indices left over would have to be adjacent on
both pentagons. This would require their difference to belong to both
$\{\pm1\}$ and $\{\pm2\}$ modulo five, which are disjoint. With five spokes, the complement of
$N$ contains both pentagons. With one spoke, rotate its index to zero.
The remaining matching edges are forced to be
$p_1p_2,p_3p_4,q_2q_4,q_1q_3$. The complement contains the five-cycle
$p_0p_1q_1q_4p_4p_0$. In each possible case that complement has an
odd cycle. In a proper three-edge-colouring of a cubic graph each
colour is a perfect matching and the other two colours alternate on
its complement. Thus the Petersen graph has no such colouring. It
is bridgeless because every inner or outer edge lies on a pentagon and each
spoke lies on a rotation of the displayed five-cycle.

For any perfect matching $N$ of a cubic source $Q$, counting matched
ends in $U$ gives $|U|=2|N\cap E_Q(U)|+|N\cap\delta_Q(U)|$.
A bridge has a shore $U$ of odd order, by the cubic degree sum.
Each of the three perfect matchings in a proper three-edge-colouring
would have to use the bridge, which is impossible. Thus an input with
a bridge may be replaced by the Petersen graph without changing the
answer. We may assume the input is nonempty, since an empty instance
can be replaced by the fixed positive instance $K_4$.

For a bridgeless input with multiple components, choose edges
$u_1v_1$ and $u_2v_2$ in distinct components, delete them and add
$u_1u_2,v_1v_2$. Each component remains connected after its edge
is deleted. Alternative paths between $u_i$ and $v_i$, together
with the two new edges, give a cycle through both new edges. An old
cycle using a deleted edge can be rerouted through the two new edges
and the alternative path in the other component. Thus each surviving
edge is on a cycle, and the combined component is bridgeless and
cubic. Proper three-edge-colourings of the original components can
be permuted to agree on the colours of the deleted edges. Giving
this colour to both new edges then extends the colourings. Conversely,
each original component has even order by cubicity. Across the cut
of size two, the perfect-matching identity forces each colour to
appear an even number of times. Hence both new edges have the same
colour. Using that colour on each restored edge gives proper
colourings of both components. Repetition gives a connected,
bridgeless cubic source in polynomial time.

Each source edge contributes four private vertices to $G_3(Q)$ and
ten edges in total, comprising two path edges, four triangle edges and
four link edges.
The centre is connected and bipartite, each $x_e$ is a distinct
central port, and every capacity is one or two. Claim~\ref{cl:hardvalue} gives fractional value three
for every output. By
Claim~\ref{cl:hardlift}, a three-colouring exists exactly when $Q$ is
three-edge-colourable, and every link has the forced marginal law
with probabilities $1/3,2/3$ at loads zero and two. Uniform sampling
of an integral three-colouring therefore finds exactly one zero-load
colour and two load-two colours on each link. Giving the list $(0,2,2)$
in the output instance preserves both answers of the reduction,
including when the source admits no integral three-edge-colouring.

For NP membership the input is $(G,f)$ with unit demands. A certificate
assigns a colour to each edge, and counting incidences checks all
capacities in $O(|V|+|E|)$ time. In the prescribed-load version the
links and their lists are part of the input, so the same certificate
also verifies the lists by counting colours on each link. The reduction
above proves hardness with every output in the stated restricted class.

Given a star decomposition, membership in the restricted instance
class can itself be tested in polynomial time, independently of an
integral three-colouring. If the decomposition is not part of the
input, include the partition into the centre and the leaves in the
certificate. One checks connectivity and bipartiteness of the centre,
the three adjacencies in each triangular leaf, the four labelled
edges in each link, the distinct central ports, and the absence of
other interpiece edges by scanning the vertices and edges. If there
is a leaf, its port $y$ has at least six incident
edges and $f(y)\le2$, so $\chi_f^{\prime *}(G)\ge3$. Equality is tested by checking
$\mathbf1/3\in P_f(G)$ using polynomial-time separation for
capacitated matching polytopes~\cite{LRT} (vertex bounds $f$,
unit edge capacities).
For a zero-leaf star, the bipartite incidence matrix together with
the coordinate rows $\pm I$ is totally unimodular, so for a nonempty
edge set the degree and box bounds give
$\chi_f^{\prime *}(G)=\max\{1,\max_v d_G(v)/f(v)\}$. An edgeless
star has value zero, so in either case equality to three is testable
in polynomial time. These checks establish membership in NP as well
as NP-hardness under the stated restrictions.
\end{theoremproof}

The Petersen instance also gives an explicit gap of one colour.
\begin{corollary}\label{cor:petersen}
There exists a star of pieces satisfying the restrictions of
Theorem~\ref{thm:hard} with
$(\chi_f^{\prime *}(G),\chi'_f(G))=(3,4)$.
\end{corollary}
\begin{proof}
Take $Q$ to be the Petersen graph. It is bridgeless and cubic, so
Claim~\ref{cl:hardvalue} gives $\chi_f^{\prime *}(G_3(Q))=3$.
The perfect-matching argument in the proof of Theorem~\ref{thm:hard}
excludes a proper three-edge-colouring of $Q$. By Claim~\ref{cl:hardlift}
we have $\chi'_f(G_3(Q))\ge4$. For the upper bound, give all spokes of
$Q$ colour four and assign colours $1,2,1,2,3$ cyclically to each
pentagon. This is proper at every vertex. In the lift, use the source
colour on the two path edges and the two single triangle edges.
Of the remaining three colours choose two, assigning each one copy of
$a_eb_e$ and two link edges. This covers the four link labels and both
$a_eb_e$ labels exactly once, respects all capacities and gives
$\chi'_f(G_3(Q))\le4$.
\end{proof}

The complexity result concerns many links at distinct ports, whereas
Proposition~\ref{prop:factor} treats arbitrary lists on one link between
two odd rings. For a single link joining two outerplanar pieces with
unit demands, can one decide in polynomial time whether a list whose
largest and smallest entries differ by three is integrally realizable
when $k$ is part of the input?

\section{Conflict of Interest Statement}

The authors declare no conflicts of interest.

\section*{Disclosure of AI Use}

During the preparation of this manuscript in December 2026, the authors
used OpenAI Codex through ChatGPT to  examine
individual proof steps, draft and revise portions of the theorem
statements and proofs, and prepare the \LaTeX{} source. The authors
take full responsibility for the mathematical arguments, conclusions,
and final text.

\end{document}